\UseRawInputEncoding
\documentclass[11pt,a4paper]{article}
\usepackage{amsmath,amssymb,amsthm}
\usepackage[margin=27mm,top=25mm,bottom=26mm]{geometry}
\usepackage{mathptmx,mathrsfs}
\usepackage{microtype}
\usepackage{xcolor,titlesec}
\usepackage{tikz}
\definecolor{linkblue}{RGB}{0,83,131}
\definecolor{headingred}{RGB}{166,37,36}
\usepackage[colorlinks=true,linkcolor=linkblue,citecolor=linkblue,urlcolor=linkblue,
  pdftitle={Global bifurcation of rotating capillary waves on a two-dimensional drop with vorticity}]{hyperref}
\numberwithin{equation}{section}
\newtheorem{theorem}{Theorem}[section]
\newtheorem{proposition}{Proposition}[section]
\newtheorem{lemma}{Lemma}[section]
\newtheorem{corollary}{Corollary}[section]
\theoremstyle{definition}
\newtheorem{remark}{Remark}[section]

\titleformat{\section}{\large\bfseries\color{headingred}}{\thesection.}{.48em}{}
\titleformat{\subsection}{\normalsize\bfseries}{\thesubsection.}{.48em}{}
\titlespacing*{\section}{0pt}{2.4ex plus .7ex minus .2ex}{1.3ex}
\titlespacing*{\subsection}{0pt}{2ex plus .5ex minus .2ex}{.8ex}
\titleformat{\part}[block]{\centering\large\bfseries\color{headingred}}
  {Part \thepart.}{.5em}{}
\titlespacing*{\part}{0pt}{3.2ex plus 1ex minus .2ex}{.5ex}
\newcommand{\dd}{\,\mathrm d}
\newcommand{\curl}{\operatorname{curl}}
\newcommand{\Div}{\operatorname{div}}
\newcommand{\R}{\mathbb R}
\newcommand{\Complex}{\mathbb C}
\newcommand{\Disk}{\mathbb D}
\newcommand{\Circle}{\mathbb T}
\newcommand{\Id}{\operatorname{Id}}
\newcommand{\mean}[1]{\left\langle #1\right\rangle}
\allowdisplaybreaks[2]
\title{Global bifurcation of rotating capillary waves on a two-dimensional drop with vorticity}
\author{Yong Zhang, Xinyi Zhang and Jialong Zhu}
\hypersetup{pdfauthor={Yong Zhang, Xinyi Zhang and Jialong Zhu}}
\date{}
\makeatletter
\renewcommand{\maketitle}{\par\noindent{\sffamily\LARGE\bfseries\raggedright
 \@title\par}\medskip\ifx\@author\@empty\else\noindent\textbf{\@author}\par\medskip\fi}
\makeatother
\renewenvironment{abstract}{\par\smallskip\hrule\medskip
  \noindent\textbf{Abstract}\par\nobreak\noindent\ignorespaces}
  {\par\medskip\hrule\smallskip}
\begin{document}
\maketitle
{\small\raggedright
 \noindent School of Mathematical Sciences, Jiangsu University, Zhenjiang, Jiangsu 212013, P.R. China\par
 \noindent \href{mailto:zhangyong@ujs.edu.cn}{\texttt{18842629891@163.com}} (Y. Zhang)\quad
  \href{mailto:3426248813@qq.com}{\texttt{3426248813@qq.com}} (X. Zhang) \quad \href{mailto:3426248813@qq.com}{\texttt{3426248813@qq.com}} (J. Zhu)\par}
\par\medskip

\begin{abstract}
We consider travelling capillary waves on the boundary of a two-dimensional drop of
inviscid incompressible fluid of prescribed area. For constant vorticity we prove
two results concerning the global curves of waves bifurcating from a disk.
First, the speed cannot become unbounded along any one of these curves while
$\log|Z'|$, with its mean subtracted, remains bounded in $C^{0,\gamma}$ for
some $1/2<\gamma<1$. Here $Z$ is the normalised Riemann map onto the drop.
Consequently the global alternative can be stated entirely in terms of
the free surface. Secondly, for each mode $n\geq3$, the two curves
bifurcating at distinct speeds form a single simple closed curve when the speeds
are sufficiently close to coalescence. We determine the local solutions at the
double root, where the two-lobed mode behaves differently. For vorticity depending
affinely on the relative stream function we obtain a global alternative involving
the speed, the chord--arc constant and the $C^{0,\gamma}$ norm of $Z$
for every $0<\gamma<1$. Finally, for rigid rotation we follow the waves from the
disk to the first self-contact and determine the number and order of the contacts.
\end{abstract}

\section{Introduction}
\subsection{The problem}

A circular drop of fluid may rotate as a rigid body without any change in the appearance of
its surface. If a wave travels round the surface of the drop, the angular velocity of the
wave can be quite different from that of the fluid. In particular, the wave may rotate even
when the fluid is irrotational. In this paper we study how the presence of vorticity affects
the bifurcation of such waves from a circle, and what happens to the waves as we continue
them beyond a neighbourhood of the circle.

Let $D_t\subset\R^2$ be the bounded, simply connected domain occupied at time $t$ by an
inviscid incompressible fluid of unit density. We denote the velocity and pressure by $u$
and $p$, respectively. The pressure exterior to the drop is taken to be zero. In the absence
of gravity the equations of motion are
\begin{equation}\label{eq:euler}
 \begin{aligned}
 u_t+(u\cdot\nabla)u&=-\nabla p,\qquad \Div u=0 &&\text{in }D_t,\\
 V_\nu&=u\cdot\nu,\qquad p=\sigma\kappa &&\text{on }\partial D_t.
 \end{aligned}
\end{equation}
Here $\nu$ is the outward unit normal, $V_\nu$ is the normal velocity of the interface and
$\sigma>0$ is the coefficient of surface tension. Our choice of sign for the curvature
$\kappa$ gives $\kappa=1/R$ on a circle of radius $R$.

We are interested in solutions of \eqref{eq:euler} for which the surface rotates about the
origin with constant angular velocity $c$ and the flow is steady in the rotating frame. Put
$J(x_1,x_2)=(-x_2,x_1)$ and $Q_t=\exp(ctJ)$. More precisely, we look for solutions of the
form
\begin{equation}\label{eq:rotation-ansatz}
 D_t=Q_tD,\qquad u(t,Q_tx)=Q_t\big(v(x)+cJx\big),\qquad p(t,Q_tx)=P(x).
\end{equation}
The relative velocity $v$ has a stream function $\psi$, with $v=J\nabla\psi$ and $\psi=0$ on
$\partial D$. We prescribe the vorticity in the \emph{inertial} frame by
\begin{equation}\label{eq:law}
 (\curl u)(t,Q_tx)=2a+\mu\psi(x),\qquad a,\mu\in\R .
\end{equation}
Thus $2a$ is the value of the vorticity at the surface. For instance, when
$\mu=0$ and $D=B_R(0)$, the velocity of the fluid is $aJx$ for every $c$.

As we shall see in section~\ref{sec:holomorphic}, the problem is to find a domain $D$ of
prescribed area $\pi R^2$, a function $\psi$ and a constant $B$ such that
\begin{equation}\label{eq:2d}
 \begin{aligned}
  (\Delta-\mu)\psi&=2(a-c) &&\text{in }D,\\
  \psi&=0 &&\text{on }\partial D,\\
  \sigma\kappa+\tfrac12(\partial_\nu\psi)^2-\tfrac12 c^2|x|^2
     &=B &&\text{on }\partial D .
 \end{aligned}
\end{equation}
Throughout the paper we assume
\begin{equation}\label{eq:gap}
 \mu>-\lambda_D,\qquad \lambda_D=\lambda_1(-\Delta,B_R),
\end{equation}
where $B_R$ is the disk of radius $R$ centred at the origin. In particular, $\lambda_D$
denotes a fixed number, even when $D$ varies. By the Faber--Krahn inequality \cite{BDPV},
the first two equations in \eqref{eq:2d} then determine $\psi$ uniquely on every domain
under consideration. Taking $D=B_R$ gives a solution for each $c$, since the stream function
is radial.

The study of relative equilibria of liquid drops has a long history. In the Hamiltonian
formulation of the free boundary problem due to Lewis, Marsden, Montgomery and Ratiu
\cite{LMMR}, rotations give rise to the conserved angular momentum. Lewis, Marsden and Ratiu
\cite{LMR} studied the bifurcation of two-lobed rigidly rotating drops. Lewis \cite{Lewis}
also considered planar drops with internal motion. A related geometrical problem arises in
the study of rotating liquid cylinders. The directrix of such a cylinder satisfies the same
curvature equation as the boundary of a rigidly rotating planar drop. Palmer and Perdomo
\cite{PP} studied the closure and embeddedness of these curves. The same
relation between curvature and squared radius occurs for an elastic ring
under uniform pressure. Djondjorov, Vassilev and Mladenov
\cite[equation~(46) and figure~3]{DVM} computed profiles with points
of contact for that problem. In section~\ref{sec:rigid} we use the ratio
of the extreme radii to follow the entire embedded branch at fixed area
and to determine the first contacts for every $n\geq2$.

For irrotational flow, Dyachenko \cite{Dya,Dya22} used conformal variables to study the
motion of a drop and travelling waves on its boundary. See also the computations of
Chernyavsky and Dyachenko \cite{CD}. Of particular relevance to the present work is the
paper of Moon and Wu \cite{MW}, who constructed global curves of rotating capillary waves on
a drop by analytic bifurcation theory. La Scala \cite{LS25,LS26} studied bifurcation in a
Craig--Sulem formulation, both for irrotational flow and for flow of constant vorticity. In
the case of a fluid layer of finite depth, Wahl\'en and Weber \cite{WWGlobal} obtained
global continua of capillary--gravity waves with general vorticity, allowing for overhanging
profiles.

For a Riemann map $Z$ of the unit disk $\Disk$ onto $D$ we use the normalisation $Z(0)=0$,
$Z'(0)>0$. We write $\Circle=\R/(2\pi\mathbb Z)$, identify $\theta$ with $e^{i\theta}$, and
denote by $d_\Circle$ the shorter angular distance. The chord--arc constant of the boundary
parametrisation is
\begin{equation}\label{eq:chord-arc}
 \chi(Z)=\inf_{\theta\ne\varphi}
  \frac{|Z(e^{i\theta})-Z(e^{i\varphi})|}{d_\Circle(\theta,\varphi)} .
\end{equation}

In the bifurcation statements $t$ denotes a curve parameter, independent of the physical
time in \eqref{eq:euler}. We use $\mathbb N=\{1,2,\ldots\}$.

\subsection{Waves of constant vorticity}

We first suppose that $\mu=0$ and keep the vorticity $2a$ fixed. Put $S=\sigma/R^3$.
When $a^2<n(n+1)S$, a wave with $n$ lobes can bifurcate at two speeds,
\begin{equation}\label{eq:constant-speeds}
 c_n^\pm=\frac{(n-1)a\pm\sqrt{(n-1)\{n(n+1)S-a^2\}}}{n}.
\end{equation}
For $a=0$ these are $\pm\sqrt{S(n-1/n)}$, as in \cite{MW}. As $n$ increases, the
absolute values of both speeds tend to infinity. Our first result concerns the speed
on a single curve issuing from one of these circles.

\begin{theorem}[Constant vorticity and the wave speed]\label{th:constant}
Let $\sigma,R>0$, $a\in\R$, $\mu=0$ and $0<\alpha<1$. Let $m\geq2$ be an integer
and $n\in m\mathbb N$. Suppose that $a^2<n(n+1)S$.
For either choice of $c_*=c_n^\pm$ there is a global curve
\[
 \{(Z_t,c_t):t\in\R\}\ \subset\ C^{2,\alpha}(\overline\Disk;\Complex)\times\R
\]
of solutions of \eqref{eq:2d}, where $D=Z_t(\Disk)$ has area $\pi R^2$.
Each $Z_t$ is a normalised Riemann map with a simple real analytic boundary curve, and
\begin{equation}\label{eq:main-symmetry}
 Z_t(e^{2\pi i/n}z)=e^{2\pi i/n}Z_t(z),\qquad
 Z_t(\bar z)=\overline{Z_t(z)} .
\end{equation}
The curve is locally real analytic after reparametrisation. Its two halves are related by a
rotation through $\pi/n$, up to reparametrisation. Near the disk we have
\begin{equation}\label{eq:main-tangent}
 Z_t(z)=Rz+\frac{Rt}{n+1}z^{n+1}+O(t^2),\qquad c_t=c_*+O(t^2).
\end{equation}
For each $1/2<\gamma<1$ and every sequence on this curve,
\begin{equation}\label{eq:main-speed}
 |c_{t_k}|\longrightarrow\infty
 \quad\Longrightarrow\quad
 \left\|\log\frac{|Z_{t_k}'|}{Z_{t_k}'(0)}\right\|_{C^{0,\gamma}(\Circle)}
       \longrightarrow\infty .
\end{equation}
Either the curve is periodic or, for every $1/2<\gamma<1$,
\begin{equation}\label{eq:constant-alternative}
 \lim_{|t|\to\infty}
 \left(\|Z_t\|_{C^{1,\gamma}(\Circle)}+\frac1{\chi(Z_t)}\right)=\infty .
\end{equation}
The curve can meet the disk again at a different speed only at the other root of mode $n$.
Such a return is impossible when $a=0$.
\end{theorem}

The estimate \eqref{eq:main-speed} does not require a lower bound on the
chord--arc constant. It applies even when two distant portions of the interface
approach one another. The restriction to a single curve is essential, as is
already clear from \eqref{eq:constant-speeds}.

Does the periodic alternative in theorem~\ref{th:constant} occur?
We shall see that it does, for either sign of the vorticity. In the following
theorem the axis of reflection is fixed as in \eqref{eq:main-symmetry}.

\begin{theorem}[Closed curves near a double root]\label{th:small-loop}
Let $\sigma,R>0$, $\mu=0$ and $0<\alpha<1$. Let $m\geq2$ be an integer and $n\in m\mathbb N$,
$n\geq3$. There exists $\varepsilon_n>0$ such that, for each fixed $a$ with
\begin{equation}\label{eq:loop-range}
 0<n(n+1)-a^2/S<\varepsilon_n ,
\end{equation}
the two local curves bifurcating at $c_n^-$ and $c_n^+$ lie on a single
simple closed real analytic curve of solutions $(Z,c)$.
Its only circular drops are $(Rz,c_n^-)$ and $(Rz,c_n^+)$. They divide
the curve into two open arcs interchanged by rotation through $\pi/n$.
On each arc there is precisely one wave for each $c_n^-<c<c_n^+$, and
the drop has exactly $n$-fold rotational symmetry. As $a\to a_0$ with
$a_0^2=n(n+1)S$, the curve shrinks to
$(Rz,(n-1)a_0/n)$ in $C^{2,\alpha}(\overline\Disk;\Complex)\times\R$.
\end{theorem}

At the double root itself, with $a=a_0$ fixed, there are only circular drops
near this point for $n\geq3$. For $n=2$ two curves of non-circular waves
cross at the disk. The distinction comes from the sign of the cubic term
in the bifurcation equation. See proposition~\ref{prop:constant-double}
and figure~\ref{fig:loop}.

\subsection{Waves with an affine vorticity law}

We next consider \eqref{eq:law} under the sole restriction \eqref{eq:gap} on $\mu$.
Let $T_\mu$ be the radial solution of $(\Delta-\mu)T_\mu=1$ in $B_R$ with zero boundary
values and put $b_\mu=T_\mu'(R)$. Denote by $\nu_j$ the eigenvalue of the
Dirichlet--Neumann operator for $\Delta-\mu$ on $\cos(j\theta)$. For $j\geq2$ set
\begin{equation}\label{eq:intro-speeds}
 \begin{aligned}
 K_j&=\frac{4b_\mu^2}{R}(\nu_j-\nu_1),\\
 \mathcal D_j&=(1+K_j)S(j^2-1)-K_j a^2,\qquad
 c_j^\pm=\frac{K_ja\pm\sqrt{\mathcal D_j}}{1+K_j}
 \quad(\mathcal D_j\geq0).
 \end{aligned}
\end{equation}
When $\mu=0$ we have $K_j=j-1$ and recover \eqref{eq:constant-speeds}.

\begin{theorem}[Affine vorticity]\label{th:main}
Fix $\sigma,R>0$, $a\in\R$, $\mu$ as in \eqref{eq:gap} and $0<\alpha<1$.
Let $m\geq2$ be an integer and $n\in m\mathbb N$ with $\mathcal D_n>0$.
For either speed $c_*=c_n^\pm$ in \eqref{eq:intro-speeds} there is a global curve
of solutions of \eqref{eq:2d} with the area, regularity and symmetries stated in
theorem~\ref{th:constant}. Its local expansion is given by \eqref{eq:main-tangent}.
Either the curve is periodic, or, for each $0<\gamma<1$,
\begin{equation}\label{eq:main-alternative}
 \lim_{|t|\to\infty}
 \left(|c_t|+\|Z_t\|_{C^{0,\gamma}(\Circle)}+\frac{1}{\chi(Z_t)}\right)
 =\infty .
\end{equation}
More precisely, on a non-periodic curve, if $|t_k|\to\infty$ and
\[
 \sup_k\bigl(|c_{t_k}|+\chi(Z_{t_k})^{-1}\bigr)<\infty ,
\]
then no subsequence of $Z_{t_k}|_\Circle$ converges uniformly.
The curve can meet the disk again at a different speed only at the other root of mode $n$.
Such a return is impossible when $a=0$.
\end{theorem}

\begin{remark}\label{rem:main}
\leavevmode
\begin{enumerate}
\item For each fixed $a$ and $\mu$, every sufficiently large mode has two distinct
bifurcation speeds. The intervals $[c_j^-,c_j^+]$ are strictly nested as $j$ increases,
whenever the endpoints are real.
\item Both \eqref{eq:constant-alternative} and \eqref{eq:main-alternative} apply when $\mu=0$. In \eqref{eq:constant-alternative} we
dispense with a bound on the speed at the expense of estimating one derivative of
the Riemann map. In \eqref{eq:main-alternative} we estimate the map itself. Neither
limit specifies which summand becomes large.
\item If the speed and $|Z'|$ stay bounded and $|Z'|$ stays away from zero, loss of
the chord--arc bound leads, on passage to a subsequence, to two arcs meeting with
opposite unit tangents. See theorem~\ref{th:conf-global}.
\item The distinction between a curve and a connected component is important here.
A component can contain several curves. When $a=0$ we exclude compact components
through the critical disks in proposition~\ref{prop:no-compact-return}. The possibility
of a closed analytic curve in this case remains open.
\end{enumerate}
\end{remark}

There is a second question suggested by \eqref{eq:main-alternative}. Can the surface
actually touch itself while the speed and the curvature remain bounded? We can answer this
question for the one-parameter family obtained by varying $a$ and $c$ together with $a=c$.
On this family the relative velocity vanishes identically. The boundary equation becomes
\[
 \sigma\kappa=B+\tfrac12 c^2|x|^2.
\]
In theorem~\ref{prop:rigid-contact} we follow the branch with $n$ lobes from the circle to
its first self-contact. For $n=2$ the minimum radius tends to zero. For $n\geq3$ it stays
positive, and the first contact occurs simultaneously at $n$ points. In both cases the
tangencies are quadratic. Here the vorticity varies with the speed,
whereas in theorems~\ref{th:constant}--\ref{th:main} the vorticity law is fixed.

\subsection{The main difficulties}

The main difficulty in proving \eqref{eq:constant-alternative} can already be seen in
\eqref{eq:constant-speeds}. Waves of arbitrarily large speed can be found as close
as we please to a circle by changing the mode of bifurcation. We show first that a
sequence of waves of large speed with $\log|Z'|$ bounded in $C^{0,\gamma}$ must
approach a circle. The proof uses the constancy of the second moment of the drop
and a lower bound for the integral of the pressure over the drop. We then show that all
waves sufficiently close to such a member of the sequence have an additional
rotational symmetry. This is incompatible with analytic continuation from a fixed
mode. A point of some importance is that two frequencies close in absolute value
to the same large frequency cannot add up to a frequency in the same narrow interval.
This observation accounts for the exponent $1/2$ in our estimate.

A different difficulty arises when the two speeds coalesce.
At a double root the transversality condition fails. We allow the vorticity
to vary in the reduction to a scalar equation and compute the first term
which depends on the amplitude. For $n\geq3$ a change of the amplitude
alone then puts the equation at fixed vorticity in the form of an ellipse.
The change of variables must be valid on the whole
ellipse, including both points at which it meets the line of circular drops.

For an irrotational fluid one can eliminate the velocity potential using holomorphic
functions. Unless $a=c$, the relative stream function solves an inhomogeneous
equation, even on a disk. After a conformal change of variables the coefficient of the
zeroth order term depends on the unknown Riemann map. An advantage of prescribing the area
is that \eqref{eq:gap} gives the same lower bound for the associated quadratic form on every
drop. This observation allows us to solve the interior problem throughout the continuation.

For the affine law a further difficulty arises in \eqref{eq:intro-speeds}. When $\mu\ne0$,
the dependence of $\nu_j$ on $j$ is no longer linear. To see why two modes cannot bifurcate
at the same speed, we regard the square of the frequency as a continuous parameter in a
Dirichlet integral. Strict concavity of its minimum gives precisely the comparison needed
for the bifurcation argument.

For irrotational flow, Moon and Wu \cite[theorem~5.2]{MW} obtained a global
alternative involving the $C^{0,\gamma}$ norm of the Riemann map for
$\gamma>4/5$. In the present problem we prescribe the area. The main step
in estimating the conformal derivative is to bound the Bernoulli constant.
For this it suffices to estimate the normal derivative of the stream
function at one point. We choose a point of the surface nearest the origin.
The Schwarz--Pick inequality then controls the area of the images of disks
internally tangent to the unit circle at its preimage. This gives the requisite
estimate by integration against the Poisson kernel. We use the H\"older
condition only in the last step, at a point where $|Z'|$ is largest, and
any positive exponent suffices.

\subsection{Outline of the paper}

Sections~\ref{sec:holomorphic} and \ref{sec:formulation} give a common formulation
of the two problems and the linearisation about the disk. In part~\ref{part:constant}
we prove theorem~\ref{th:small-loop} in section~\ref{sec:local}, continue the
local curves in section~\ref{sec:global2} and prove theorem~\ref{th:constant}
in section~\ref{sec:speed}. Section~\ref{sec:rigid} deals with rigidly rotating
drops. In part~\ref{part:affine} we compare the
Dirichlet--Neumann eigenvalues for the affine law and prove theorem~\ref{th:main}
in section~\ref{sec:affine-global}. Section~\ref{sec:radial} treats continuation
in the class of radial graphs. The proof of analyticity of the free boundary,
common to the two parts, is given in appendix~\ref{sec:regularity}.

\section{Holomorphic coordinates}\label{sec:holomorphic}

In this section we pass to coordinates rotating with the wave and then map the drop
conformally onto a fixed disk. We keep track of the normalisation of the Riemann map, since
a change of scale would change the area of the drop.

\subsection{The stream function in the rotating frame}

Let $y(t)=Q_t x(t)$ be the path of a fluid particle. It follows from
\eqref{eq:rotation-ansatz} that $\dot x=v(x)$ and
\[
 Q_t^{-1}\ddot y=(v\cdot\nabla)v+2cJv-c^2x .
\]
On the other hand, the normal velocity of the surface at $Q_tx$ is $cJx\cdot\nu(x)$.
Equating this with the normal component of $u$ gives $v\cdot\nu=0$. Thus \eqref{eq:euler}
takes the form
\begin{equation}\label{eq:rotframe}
 \begin{aligned}
 (v\cdot\nabla)v+2cJv&=-\nabla(P-\tfrac12 c^2|x|^2)
                       &&\text{in }D,\\
 \Div v&=0 &&\text{in }D,\\
 v\cdot\nu&=0,\qquad P=\sigma\kappa &&\text{on }\partial D.
 \end{aligned}
\end{equation}
Since $D$ is simply connected and $\curl(-Jv)=-\Div v=0$, we can write $\nabla\psi=-Jv$.
Here $\curl v=\partial_1v_2-\partial_2v_1$. The derivative of $\psi$ in the direction $J\nu$
is $-v\cdot\nu$, so $\psi$ is constant on the boundary. We choose this constant to be zero.
Notice that the vorticity in \eqref{eq:law} is $\Delta\psi+2c$. It is constant along the
streamlines of $v$, as required by the curl of the first equation in \eqref{eq:rotframe}.

Using $(v\cdot\nabla)v=\nabla(|v|^2/2)+(\curl v)Jv$ and \eqref{eq:law} we obtain
\[
 \nabla\left(P+\tfrac12|\nabla\psi|^2-2a\psi
                    -\tfrac12\mu\psi^2-\tfrac12 c^2|x|^2\right)=0.
\]
We denote the constant in parentheses by $B$. Evaluating it on the free surface gives the
last equation of \eqref{eq:2d}. Conversely, given a solution of \eqref{eq:2d}, put
\begin{equation}\label{eq:recover}
 v=J\nabla\psi,\qquad
 P=B-\tfrac12|\nabla\psi|^2+2a\psi+\tfrac12\mu\psi^2+\tfrac12 c^2|x|^2 .
\end{equation}
Reversing the calculation gives \eqref{eq:rotframe} and hence \eqref{eq:euler}. In
particular, the reduction is valid in the presence of stagnation points.

\subsection{The Riemann map and the area of the drop}

We identify the plane with $\Complex$. Suppose that $D$ is invariant under rotation through
$2\pi/m$ and reflection in the real axis, where $m\geq2$. The origin belongs to $D$. Indeed,
conjugating the rotation by a Riemann map gives a non-identity automorphism of $\Disk$ of
finite order. Its interior fixed point maps to the origin. Uniqueness of the normalised
Riemann map therefore gives
\begin{equation}\label{eq:map-symmetry}
 Z(e^{2\pi i/m}z)=e^{2\pi i/m}Z(z),\qquad Z(\bar z)=\overline{Z(z)} .
\end{equation}
If $\partial D$ is a $C^{2,\alpha}$ Jordan curve, the Kellogg--Warschawski theorem
\cite{Pommerenke} gives a $C^{2,\alpha}$ diffeomorphism of the closures. In particular $Z'$
has no zeros on $\overline\Disk$.

It will be convenient to take the logarithm of the derivative of the Riemann map. Write
\[
 Z'=\ell e^g,\qquad \ell=Z'(0)>0,\qquad g(0)=0,\qquad
 h(\theta)=\Re g(e^{i\theta}).
\]
Then $h$ is even, $2\pi/m$-periodic and has mean zero. Conversely, for such a function $h\in
C^{1,\alpha}(\Circle)$ there is a unique holomorphic $g$ whose boundary values are
$h+i\mathcal H h$. Our convention for the circular Hilbert transform is
\[
 \mathcal H\cos(j\theta)=\sin(j\theta),\qquad
 \mathcal H\sin(j\theta)=-\cos(j\theta)\quad(j\geq1),\qquad \mathcal H1=0.
\]
Harmonic extension and boundedness of $\mathcal H$ on H\"older spaces give
$\|g\|_{C^{1,\alpha}(\overline\Disk)}\leq C\|h\|_{C^{1,\alpha}}$. We recover $Z=Z_h$ by
taking
\begin{equation}\label{eq:conformal-area}
 \ell=R\left(\frac1\pi\int_\Disk|e^{g(z)}|^2\dd A(z)\right)^{-1/2},
 \qquad Z_h(z)=\ell\int_0^z e^{g(w)}\dd w .
\end{equation}
Here $\mathrm dA$ denotes planar area measure. In particular $\int_\Disk|Z_h'|^2\dd A=\pi
R^2$, and \eqref{eq:map-symmetry} follows by integration. The circle corresponds to $h=0$.

\begin{lemma}\label{lem:chart}
The map $Z_h$ in \eqref{eq:conformal-area} is one-to-one on $\overline\Disk$ if and only if
$\chi(Z_h)>0$. In this case it maps $\Disk$ onto a domain of area $\pi R^2$. The condition
$\chi(Z_h)>0$ is open in the space of admissible boundary data $h$ with the $C^{1,\alpha}$
norm.
\end{lemma}

\begin{proof}
If $Z_h$ is one-to-one, the quotient in \eqref{eq:chord-arc} extends continuously to the
diagonal with value $|Z_h'(e^{i\theta})|>0$. Conversely, a positive chord--arc constant
gives a Jordan curve. By the argument principle the number of preimages of a point off the
curve equals its winding number. The latter is zero in the unbounded component and must be
$+1$ in the bounded component, since the map is open and non-constant. No interior point can
map to the curve, again by openness. This proves injectivity and the change of variables
formula gives the area. Finally, integration on the shorter arc gives
\[
 |\chi(Z_1)-\chi(Z_2)|\leq
 \|\partial_\theta(Z_1-Z_2)\|_{L^\infty(\Circle)}.
\]
The last assertion follows from \eqref{eq:conformal-area}.
\end{proof}

\subsection{The equations on the disk}

Put $\zeta=e^{i\theta}$ and $s(\theta)=|Z'(\zeta)|=\ell e^{h(\theta)}$. The outward unit
normal and the positively oriented unit tangent at $Z(\zeta)$ are $\zeta Z'(\zeta)/s$ and
$i\zeta Z'(\zeta)/s$, respectively. The tangent makes an angle $\theta+\pi/2+\mathcal Hh$
with the real axis. Differentiating this angle with respect to arclength gives
\begin{equation}\label{eq:conformal-curvature}
 \kappa\circ Z=\frac{1+\partial_\theta\mathcal Hh}{s}
              =\frac{1+|D_\theta|h}{s},
\end{equation}
where $|D_\theta|$ is the Fourier multiplier with symbol $|j|$.

If $\widehat\psi=\psi\circ Z$, conformality gives
\begin{equation}\label{eq:conformal-pullback}
 \begin{aligned}
 (\Delta-\mu |Z'|^2)\widehat\psi&=2(a-c)|Z'|^2 &&\text{in }\Disk,\\
 \widehat\psi&=0 &&\text{on }\Circle,\\
 (\partial_\nu\psi)\circ Z&=s^{-1}\partial_r\widehat\psi &&\text{on }\Circle .
 \end{aligned}
\end{equation}
For the last equality we used the fact that $DZ$ takes the outward radial vector to $s\nu$.
Let $T_{\mu,D}$ solve $(\Delta-\mu)T_{\mu,D}=1$ in $D$ with zero boundary values. On putting
$\widehat T=T_{\mu,D}\circ Z$ we have
\begin{equation}\label{eq:torsion}
 (\Delta-\mu |Z'|^2)\widehat T=|Z'|^2,\qquad
 \widehat T|_\Circle=0,\qquad \widehat\psi=2(a-c)\widehat T .
\end{equation}
In particular the same Dirichlet problem serves for every choice of the two parameters $a$
and $c$ on a given drop.

\section{Formulation for bifurcation analysis}\label{sec:formulation}

\subsection{An equation for the logarithm of the conformal derivative}

Let $\mean{f}=(2\pi)^{-1}\int_0^{2\pi}f(\theta)\dd\theta$. For fixed $m\geq2$ and
$0<\alpha<1$ we introduce the real Banach space
\[
 X=X_m=\{h\in C^{1,\alpha}(\Circle):
 h(-\theta)=h(\theta)=h(\theta+2\pi/m),\ \mean{h}=0\}
\]
and the open set $\mathcal U=\{h\in X:\chi(Z_h)>0\}$. We shall suppress the subscript $h$ on
$Z_h$ when there is no possibility of confusion. Multiplication of the last equation in
\eqref{eq:2d} by $s$ gives
\begin{equation}\label{eq:weighted}
 \sigma(1+|D_\theta|h)+\mathcal Q(c,h)=Bs,\qquad
 \mathcal Q(c,h)=\frac{(\partial_r\widehat\psi)^2}{2s}
                    -\frac{c^2}{2}|Z|^2s .
\end{equation}
Taking the mean of this equation determines the constant
\begin{equation}\label{eq:mean-B}
 B=B(c,h)=\frac{\sigma+\mean{\mathcal Q(c,h)}}{\mean{s}}.
\end{equation}
We can now invert $|D_\theta|$ on functions of mean zero. The resulting equation is
\begin{equation}\label{eq:conformal-compact}
 \begin{aligned}
 \mathcal F(c,h)&=h-\mathcal K(c,h)=0,\\
 \mathcal K(c,h)&=|D_\theta|^{-1}
   \left[\frac{B(c,h)s-\mathcal Q(c,h)}{\sigma}-1\right].
 \end{aligned}
\end{equation}
By \eqref{eq:mean-B} the term in brackets has zero mean. Each of the preceding steps is
reversible. In particular a zero of $\mathcal F$ gives a solution of \eqref{eq:2d} by
\eqref{eq:conformal-area} and \eqref{eq:torsion}, and a solution of the original Euler
equations by \eqref{eq:recover} and \eqref{eq:rotation-ansatz}. On a disk the term in
brackets vanishes, so that $\mathcal F(c,0)=0$ for all $c$. We generally keep $a$ and $\mu$
fixed and suppress them in the notation for $\mathcal F$.

\subsection{Analyticity and compactness}

\begin{lemma}\label{lem:map}
The map $\mathcal K:\R\times\mathcal U\to X$ is real analytic and takes bounded sets into
bounded sets in $C^{2,\alpha}(\Circle)$. In particular it is compact as a map into $X$, and
$D_h\mathcal F(c,h)$ is Fredholm of index zero throughout $\R\times\mathcal U$.
\end{lemma}

\begin{proof}
Put $w=|Z'|^2$. First observe that for $\varphi\in H^1_0(\Disk)$ and $\Phi=\varphi\circ Z^{-1}$,
\begin{equation}\label{eq:conf-global-weighted-gap}
 \int_\Disk w\varphi^2\dd A=\int_D\Phi^2\dd x
 \leq\frac1{\lambda_D}\int_D|\nabla\Phi|^2\dd x
 =\frac1{\lambda_D}\int_\Disk|\nabla\varphi|^2\dd A .
\end{equation}
Here we used the Faber--Krahn inequality and conformal invariance of the Dirichlet integral.
It follows that
\begin{equation}\label{eq:coercivity}
 \int_\Disk(|\nabla\varphi|^2+\mu w\varphi^2)\dd A
 \geq \min\{1,1+\mu/\lambda_D\}\int_\Disk|\nabla\varphi|^2\dd A .
\end{equation}
The constant on the right is positive and independent of the Riemann map.

By \eqref{eq:conformal-area}, $h\mapsto w$ is real analytic with values in
$C^{1,\alpha}(\overline\Disk)$. By \eqref{eq:coercivity} and Dirichlet regularity,
$\Delta-\mu w$ is an isomorphism from the subspace of $C^{3,\alpha}(\overline\Disk)$ with
zero trace onto $C^{1,\alpha}(\overline\Disk)$. Analyticity of inversion gives the real
analytic dependence of $\widehat T$ on $h$. By uniqueness, $\widehat T$ has the rotation and
reflection symmetries of $w$.

To check the bound on bounded sets, observe that a bound on $\|h\|_X$ controls
$\|w\|_{C^{1,\alpha}}$ and both $s$ and $1/s$ in $C^{1,\alpha}$. Testing \eqref{eq:torsion}
with $\widehat T$ gives a uniform $H^1_0$ bound. The $W^{2,p}$ estimate for $\Delta\widehat
T=w(1+\mu\widehat T)$ on the disk, followed by the Schauder estimate, gives a uniform
$C^{3,\alpha}$ bound. Thus the term in brackets in \eqref{eq:conformal-compact} is bounded
in $C^{1,\alpha}$ for bounded $c$. Since $\partial_\theta |D_\theta|^{-1}=-\mathcal H$ on
functions of mean zero, $\mathcal K$ takes values analytically in $C^{2,\alpha}$ with the
asserted bound. The embedding into $C^{1,\alpha}$ is compact. The same factorisation makes
$D_h\mathcal K$ a compact linear operator, proving the lemma.
\end{proof}

\subsection{Two identities for the Bernoulli constant}

We shall need an estimate for $B$ which does not involve a norm of the second derivative of
$Z$. The first of the following identities is just \eqref{eq:mean-B}. The second is obtained
by dilating the drop.

\begin{lemma}\label{lem:dilation}
Let $L=|\partial D|$ and $q=\partial_r\widehat\psi|_\Circle$. Every solution of \eqref{eq:2d} satisfies
\begin{align}
 BL&=2\pi\sigma+\frac12\int_0^{2\pi}\frac{q^2}{s}\dd\theta
             -\frac{c^2}{2}\int_{\partial D}|x|^2\dd s,\label{eq:BL}\\
 2|D|B&=\sigma L+2\int_D|\nabla\psi|^2\dd x+\mu\int_D\psi^2\dd x
                      -2c^2\int_D|x|^2\dd x .\label{eq:BA}
\end{align}
\end{lemma}

\begin{proof}
Integrating \eqref{eq:weighted} in $\theta$ gives \eqref{eq:BL}. For the second identity we
multiply the Bernoulli equation by $x\cdot\nu$ and integrate with respect to arclength. We
have
\[
 \int_{\partial D}x\cdot\nu\dd s=2|D|,\qquad
 \int_{\partial D}\kappa\,x\cdot\nu\dd s=L,\qquad
 \int_{\partial D}|x|^2 x\cdot\nu\dd s=4\int_D|x|^2\dd x .
\]
The middle equality follows by integrating the derivative of $x\cdot J\nu$ along the curve.
For the remaining term we use the planar identity
\[
 \Div\left((x\cdot\nabla\psi)\nabla\psi-\tfrac12 x|\nabla\psi|^2\right)
 =(x\cdot\nabla\psi)\Delta\psi.
\]
Since $\psi$ vanishes on $\partial D$, integration gives
\begin{align*}
 \tfrac12\int_{\partial D}(x\cdot\nu)(\partial_\nu\psi)^2\dd s
 &=-4(a-c)\int_D\psi\dd x-\mu\int_D\psi^2\dd x\\
 &=2\int_D|\nabla\psi|^2\dd x+\mu\int_D\psi^2\dd x .
\end{align*}
In the last step we tested the interior equation against $\psi$. This proves \eqref{eq:BA}.
\end{proof}

\begin{remark}
The same calculation has a variational interpretation. With $a,c,\mu$ fixed, consider
\[
 \sigma|\partial D|+\tfrac12\int_D\big(|\nabla\psi|^2+\mu\psi^2\big)\dd x
                  -\tfrac12 c^2\int_D |x|^2\dd x ,
\]
where $\psi$ solves the Dirichlet problem in \eqref{eq:2d}. Under a smooth normal
displacement $f$ the derivative $\psi'[f]$ at fixed interior points satisfies
$(\Delta-\mu)\psi'[f]=0$. Thus $\int_D(\nabla\psi\cdot\nabla\psi'[f]+\mu\psi\psi'[f])\dd
x=0$ by the zero trace of $\psi$. The first variation is the integral of the left-hand side
of the Bernoulli equation against $f\dd s$, and $B$ is the multiplier for the area. When
$\mu=0$ the functional is the energy less $c$ times the angular momentum, as one sees by
completing the square in the velocity \cite{LMMR,Lewis}.
\end{remark}

\subsection{Linearisation about the circle}

Write $e_j(\theta)=\cos(j\theta)$ and $[f]_j=2\mean{f e_j}$ for $j\geq1$.
As in the introduction, put $T_\mu(r)=T_{\mu,B_R}(r)$ and
$b_\mu=T_\mu'(R)$. We have $b_\mu>0$. Indeed, testing the equation
for $T_\mu$ against its positive part gives $T_\mu\leq0$ by coercivity,
and the conclusion follows from the boundary point lemma. For $\mu<0$
one can apply the lemma to the Laplacian since $\Delta T_\mu\geq1$.
Let $\zeta_j$ be the solution, regular at the origin, of
\[
 \zeta_j''+\frac1r\zeta_j'-\left(\frac{j^2}{r^2}+\mu\right)\zeta_j=0,
 \qquad \zeta_j(R)=1,\qquad \nu_j=\zeta_j'(R).
\]
Thus $\nu_j$ is the eigenvalue of the Dirichlet--Neumann operator for
$\Delta-\mu$ corresponding to $e_j$. For instance, if $\mu>0$, then
\[
 \zeta_j(r)=\frac{I_j(\sqrt\mu\,r)}{I_j(\sqrt\mu\,R)},\qquad
 b_\mu=\frac{I_1(\sqrt\mu\,R)}{\sqrt\mu\,I_0(\sqrt\mu\,R)},
\]
where $I_j$ is the modified Bessel function of the first kind. If
$\mu=0$, we have $\zeta_j(r)=(r/R)^j$ and $b_0=R/2$.

\begin{lemma}\label{lem:disk-linearisation}
Let $S=\sigma/R^3$, $K_j=4b_\mu^2(\nu_j-\nu_1)/R$ and set
\begin{equation}\label{eq:aff}
 \lambda_j(c,a,\mu)=R\bigl[S(j^2-1)-c^2-K_j(c-a)^2\bigr].
\end{equation}
Then for $f\in X$ and $j\in m\mathbb N$ we have
\begin{equation}\label{eq:conformal-spectrum}
 [D_h\mathcal F(c,0)f]_j
 =\frac{R^2}{\sigma j(j+1)}\lambda_j(c,a,\mu)[f]_j .
\end{equation}
\end{lemma}

\begin{proof}
We first compute the effect of an arbitrary normal displacement
$f\in C^{2,\alpha}(\partial D)$ at the disk $D=B_R(0)$, keeping $a$,
$c$ and $\mu$ fixed. Extend $f\nu$ to a $C^{2,\alpha}$ vector field $V$
on $\overline D$ and put $\Phi_\varepsilon=\Id+\varepsilon V$.
For small $|\varepsilon|$ this is a diffeomorphism onto its image.
Let $\psi_\varepsilon$ solve the Dirichlet problem in \eqref{eq:2d}
on $\Phi_\varepsilon(D)$, and put $U_\varepsilon=\psi_\varepsilon\circ
\Phi_\varepsilon$. The operator on the fixed disk is
\[
 \mathscr L_\varepsilon w
 =\bigl((\Delta-\mu)(w\circ\Phi_\varepsilon^{-1})\bigr)
      \circ\Phi_\varepsilon .
\]
By the chain rule its coefficients depend analytically on $\varepsilon$
in $C^{0,\alpha}(\overline D)$. On $C^{2,\alpha}(\overline D)$ with
zero trace, $\mathscr L_0$ is an isomorphism onto
$C^{0,\alpha}(\overline D)$ by \eqref{eq:gap} and the Dirichlet estimate.
It remains so for small $|\varepsilon|$. Thus
$U_\varepsilon=\mathscr L_\varepsilon^{-1}(2(a-c))$ depends analytically
on $\varepsilon$, even for displacements which do not preserve area.

Write $\psi=\psi_0$ and $\dot U=\partial_\varepsilon U_\varepsilon|_{\varepsilon=0}$.
The derivative at a fixed interior point is
$\psi'[f]=\dot U-\nabla\psi\cdot V$.
On each compact subset of $D$ we have
$\mathscr L_\varepsilon U_\varepsilon
 =\mathscr L_\varepsilon(\psi\circ\Phi_\varepsilon)=2(a-c)$
for sufficiently small $|\varepsilon|$. Differentiating the difference
at zero and using $\dot U=0$ on the boundary gives
\begin{equation}\label{eq:stream-shape-derivative}
 (\Delta-\mu)\psi'[f]=0\quad\text{in }D,\qquad
 \psi'[f]=-f\partial_\nu\psi\quad\text{on }\partial D.
\end{equation}
Differentiating $(\nabla\psi_\varepsilon)\circ\Phi_\varepsilon
=(D\Phi_\varepsilon)^{-T}\nabla U_\varepsilon$ at zero gives
$\nabla\psi'[f]+D^2\psi\,V$. Since $\nabla\psi$ is normal to the surface,
the variation of the unit normal makes no contribution to the variation
of $\partial_\nu\psi$. Using the first variation of curvature, we find that the derivative
of the left-hand side of the Bernoulli equation is
\begin{equation}\label{eq:normal-shape-residual}
 -\sigma(\partial_s^2+\kappa^2)f
 +\partial_\nu\psi\bigl(\partial_\nu\psi'[f]+f\partial_{\nu\nu}\psi\bigr)
 -c^2(x\cdot\nu)f,
\end{equation}
where $s$ denotes arclength in this formula. A tangential displacement
differentiates the Bernoulli expression along the interface, where it
is constant.

On the disk, $\psi_0=2(a-c)T_\mu$. Differentiating the equation for
$T_\mu$ in $r$ gives $T_\mu'=b_\mu\zeta_1$. Thus
$\psi_0''(R)=\nu_1\psi_0'(R)$, whereas the $j$th cosine coefficient of
$\psi'[f]$ is $-\psi_0'(R)\zeta_j(r)[f]_j$. Substituting in
\eqref{eq:normal-shape-residual}, we obtain the multiplier
\[
 \frac{\sigma}{R^2}(j^2-1)+\psi_0'(R)^2(\nu_1-\nu_j)-c^2R
 =\lambda_j(c,a,\mu).
\]

It remains to relate a variation of $h$ to a normal displacement.
For $\dot h=e_j$ we have $\dot g=z^j$. The mean value property in
\eqref{eq:conformal-area} gives $\dot\ell=0$, whence
$\dot Z=Rz^{j+1}/(j+1)$. Taking the normal component on the circle
gives $Re_j/(j+1)$. The same calculation applies coefficient by
coefficient to any $\dot h\in X$, by integration of the Taylor
series in the open disk and passage to the boundary. Finally, in
\eqref{eq:conformal-compact} the Bernoulli expression less its
constant is multiplied by $|Z'|$, which equals $R$ at the disk.
The derivative of this factor is multiplied by zero and the variation
of $B$ affects only the mean. Applying $\sigma^{-1}|D_\theta|^{-1}$
now gives \eqref{eq:conformal-spectrum}.
\end{proof}

\part{Constant vorticity}\label{part:constant}
\section{Bifurcation from the circular drop}\label{sec:local}
\subsection{The bifurcation values}

When $\mu=0$ the relative stream function on the disk is
$\psi_0(r)=(a-c)(r^2-R^2)/2$. Since $b_0=R/2$ and $\nu_j=j/R$,
lemma~\ref{lem:disk-linearisation} gives
\begin{equation}\label{eq:constant-symbol}
 \frac{\lambda_j(c,a,0)}{R}
   =S(j^2-1)-c^2-(j-1)(c-a)^2.
\end{equation}
The roots in $c$ are precisely \eqref{eq:constant-speeds} with $n=j$.
On dividing by $j^2-1$, the last two terms become
$-c^2/(j^2-1)$ and $-(c-a)^2/(j+1)$. Thus distinct modes cannot be critical
at the same speed.

We record the property of the symbol used in the local construction and in
section~\ref{sec:global2}. In the notation of \eqref{eq:intro-speeds} it is
\begin{equation}\label{eq:separation}
 K_j>0,\qquad \frac{K_{j+1}}{(j+1)^2-1}<\frac{K_j}{j^2-1}
 \qquad (j\geq2).
\end{equation}
We have just verified \eqref{eq:separation} for constant vorticity. To avoid
repeating the argument in part~\ref{part:affine}, we give the proofs for any
$\mu$ satisfying \eqref{eq:gap} and \eqref{eq:separation}, except where we
explicitly set $\mu=0$. Under \eqref{eq:separation},
\begin{equation}\label{eq:global2-normalized-spectrum}
 \frac{\lambda_j(c,a,\mu)}{R(j^2-1)}
 =S-\frac{c^2}{j^2-1}-\frac{K_j}{j^2-1}(c-a)^2
\end{equation}
is strictly increasing in $j\geq2$ unless $c=a=0$, in which case
it equals $S>0$. In particular, at any given speed at most one mode
can belong to the kernel. For ease of reference, put
\begin{equation}\label{eq:crit2}
 \mathcal D_j=(1+K_j)S(j^2-1)-K_j a^2,\qquad
 c_j^\pm=\frac{K_j a\pm\sqrt{\mathcal D_j}}{1+K_j}
 \quad(\mathcal D_j\geq0).
\end{equation}
If $\mathcal D_n\geq0$ and $j>n$, then $\lambda_j$ is strictly
positive at both roots of $\lambda_n$. Since $\lambda_j$ is a
quadratic in $c$ with negative leading coefficient, $\mathcal D_j>0$
and
\begin{equation}\label{eq:speed-order}
 c_j^-<c_n^-\leq c_n^+<c_j^+.
\end{equation}

\subsection{The local curves and their symmetries}

We shall need a symmetry property of \emph{all} small-amplitude
solutions near a critical circle. To include the case in which the
two speeds in \eqref{eq:crit2} coincide, we keep track of both $c$
and $a$ in the following reduction.

\begin{lemma}\label{lem:local-reduction}
Suppose $\lambda_n(c_0,a_0,\mu)=0$ for $n\in m\mathbb N$. In a
neighbourhood of $(c_0,a_0,0)$ all non-circular solutions are given by
\begin{equation}\label{eq:local-reduction}
 h=h(c,a,t)=t e_n+W(c,a,t),\qquad G(c,a,t)=0,\qquad t\ne0,
\end{equation}
where $t=[h]_n$, $W=O(t^2)$ in $X$, $[W]_n=0$, and $W$ and $G$
are real analytic. The function $G$ is even in $t$ and
\begin{equation}\label{eq:reduced-symbol}
 G(c,a,0)=\frac{2}{SR}\lambda_n(c,a,\mu).
\end{equation}
Moreover $h(c,a,t)$ is $2\pi/n$-periodic, and
\begin{equation}\label{eq:half-turn}
 h(c,a,-t)(\theta)=h(c,a,t)(\theta+\pi/n).
\end{equation}
In particular, the first non-zero cosine coefficient of each such
non-circular solution is the $n$th, and the drop has exactly $n$-fold
rotational symmetry.
\end{lemma}

\begin{proof}
For the calculation below it will be convenient to use the Bernoulli
condition before multiplication by $|Z'|$. Denoting the projection
off the mean by $\Pi f=f-\mean{f}$, let
\[
 \mathcal R(c,a,h)=\frac{2}{S\ell^2}\Pi\left(
 \sigma\kappa\circ Z+\frac{(\partial_r\widehat\psi)^2}{2|Z'|^2}
                   -\frac{c^2}{2}|Z|^2\right).
\]
This is an analytic mapping into the space $Y$ defined as $X$ with
$C^{1,\alpha}$ replaced by $C^{0,\alpha}$. Its zeros are precisely
those of \eqref{eq:conformal-compact}. At a circle,
$D_h\mathcal R=2|D_\theta|D_h\mathcal F$, and
$|D_\theta|:X\to Y$ is an isomorphism. By
\eqref{eq:conformal-spectrum} and \eqref{eq:global2-normalized-spectrum},
the kernel at $(c_0,a_0,0)$ is spanned by $e_n$. The range consists
of all $f\in Y$ with $[f]_n=0$, since it is contained in this space
and has codimension one by the Fredholm property.

Write $P_nf=[f]_n e_n$. The implicit function theorem applied to
\[
 (I-P_n)\mathcal R(c,a,t e_n+W)=0,\qquad [W]_n=0
\]
gives a unique analytic $W$ near the point in question. We have
$W(c,a,0)=0$ and $W_t(c,a,0)=0$, the latter since $D_h\mathcal R$
at each circle preserves the span of $e_n$. Repeating the argument in
the even $n$-fold subspace gives the same $W$ by uniqueness. A shift
by $\pi/n$ preserves this subspace and commutes with the equation.
Indeed the corresponding change of the Riemann map is
$Z(z)\mapsto e^{-i\pi/n}Z(e^{i\pi/n}z)$. Since the shift takes $e_n$
to $-e_n$, uniqueness gives \eqref{eq:half-turn}. The last equation
to be solved, after division by $t$, is
\[
 G(c,a,t):=\frac{n+1}{t}[\mathcal R(c,a,h(c,a,t))]_n=0 .
\]
The numerator is odd in $t$, and \eqref{eq:conformal-spectrum}
gives the analytic extension \eqref{eq:reduced-symbol} at $t=0$.
Finally any rotational symmetry of the drop is also a period of $h$,
by uniqueness of the normalised Riemann map. As $[h]_n=t\ne0$, the
least positive period must be $2\pi/n$.
\end{proof}

\begin{theorem}\label{th:2d}
Fix $a\in\R$ and $\mu>-\lambda_D$. If $c_*$ is not a root of
$\lambda_j$ for any $j\in m\mathbb N$, the only solutions near
$(c_*,0)$ are circular drops. If $\mathcal D_n>0$ and
$c_*=c_n^\pm$ for $n\in m\mathbb N$, there exist $\varepsilon>0$
and a real analytic curve $(c(t),h(t))$, $|t|<\varepsilon$, of
solutions of \eqref{eq:conformal-compact} such that
\begin{equation}\label{eq:local-expansion}
 h(t)=t e_n+O(t^2),\qquad c(t)=c_*+O(t^2),\qquad
 c(-t)=c(t),\qquad h(-t)(\theta)=h(t)(\theta+\pi/n).
\end{equation}
In a neighbourhood of $(c_*,0)$ this curve, with $t\ne0$, accounts
for all the non-circular solutions.
\end{theorem}

\begin{proof}
In the first case the linearisation is injective by
\eqref{eq:conformal-spectrum}, and hence invertible since it is
Fredholm of index zero. The assertion follows by the implicit
function theorem. In the second case
\[
 \partial_c\lambda_n(c_n^\pm,a,\mu)=\mp2R\sqrt{\mathcal D_n}\ne0 .
\]
This is precisely the transversality condition of Crandall and
Rabinowitz~\cite{CR}, since the range of $D_h\mathcal F$ consists
of functions with vanishing $n$th cosine coefficient. Equivalently,
by \eqref{eq:reduced-symbol}, the equation $G(c,a,t)=0$ can be solved
uniquely for $c$ as an analytic function of $t$. Its evenness and
\eqref{eq:half-turn} give \eqref{eq:local-expansion}.
\end{proof}

If $\mu=0$, the circulation around the drop is $2a\pi R^2$ by Stokes'
theorem. If $\mu\ne0$ and $c\ne a$, the vorticity varies in the
interior since the stream function cannot be constant. On taking
$c=a$ we obtain rigid rotation and the critical condition reduces
to $a^2=S(n^2-1)$. For $n=2$ this is the familiar two-lobed
bifurcation value $a^2=3S$ of \cite{LMR}.

\subsection{Coincident wave speeds}

The vanishing of $\mathcal D_n$ leaves the dimension of the kernel
unchanged. What fails in this case is transversality with respect to
the wave speed. We first describe what happens when $a$ is allowed
to vary.

\begin{proposition}\label{prop:double-root}
Let $n\in m\mathbb N$. Suppose that $\mathcal D_n=0$ at $a=a_0$ and put
$c_0=K_n a_0/(1+K_n)$. Near $(c_0,a_0,0)$ the non-circular solutions
are parametrised by $(c,t)$, $t\ne0$, with $a=A(c,t)$ real analytic
and even in $t$. There is a real analytic even function $C(t)$,
$C(0)=c_0$, for which
\begin{equation}\label{eq:fold}
 A_c(C(t),t)=0,\qquad
 A_{cc}(c_0,0)=\frac{1+K_n}{K_n(c_0-a_0)}\ne0.
\end{equation}
Thus for each sufficiently small non-zero amplitude the graph of $a$
as a function of $c$ has a strict local maximum if $a_0>0$ and a
strict local minimum if $a_0<0$.
\end{proposition}

\begin{proof}
Since $a_0\ne0$, we have $\partial_a\lambda_n=2RK_n(c_0-a_0)\ne0$
at the double root. We can therefore solve $G(c,a,t)=0$ for
$a=A(c,t)$ by lemma~\ref{lem:local-reduction}. At $t=0$ this is just
$\lambda_n(c,A(c,0),\mu)=0$. Differentiating twice gives
$A_c(c_0,0)=0$ and the second identity of \eqref{eq:fold}. Another
application of the implicit function theorem gives $C(t)$ and proves
the assertion.
\end{proof}

For fixed $a=a_0$ one needs to know on which side of $a_0$ the
extremum in proposition~\ref{prop:double-root} lies. In the case
of constant vorticity this question can be answered explicitly.

\begin{proposition}\label{prop:constant-double}
Let $\mu=0$, $n\in m\mathbb N$, $a=a_0$ with $a_0^2=n(n+1)S$, and
$c_0=(n-1)a_0/n$. If $n\geq3$, the only solutions sufficiently near
$(c_0,0)$ at this fixed vorticity are circular drops. If $n=2$, the
non-circular solutions near $(c_0,0)$ lie on two real analytic
curves, given for small $t\ne0$ by
\begin{equation}\label{eq:double-two}
 c_\pm(t)=c_0\pm\sqrt{S/18}\,t+O(t^2),\qquad
 h_\pm(t)=t e_2+O(t^2).
\end{equation}
A rotation by $\pi/2$ interchanges the two curves and takes $t$ to
$-t$.
\end{proposition}

\begin{proof}
We compute the coefficient of $t^2$ in $G(c_0,a_0,t)$. By
lemma~\ref{lem:local-reduction} we may write
\[
 w=z^n,\qquad Z(z)=\ell zP(w),\qquad
 P(w)=\sum_{k\geq0}p_k w^k,\qquad d(w)=P(w)+nwP'(w).
\]
Here $p_0=1$, the coefficients are real, and $Z'=\ell d$.
Since $\log d=g$, comparison of the first coefficients gives
$u:=p_1=t/(n+1)$ exactly. On $|w|=1$, set
\[
 L=\frac{R^2}{\ell^2}=\sum_{k\geq0}(1+nk)p_k^2,\qquad
 N=\sum_{j,k\geq0}(1+n\min(j,k))p_jp_k w^{j-k}.
\]
The identity for $L$ follows from the area formula. To see the meaning
of $N$, let $\mathcal P$ denote harmonic extension from $\Circle$
to $\Disk$. Since $\Delta|Z|^2=4|Z'|^2$, we have
\[
 \widehat\psi=\frac{a-c}{2}\bigl(|Z|^2-\mathcal P(|Z|^2|_{\Circle})\bigr),
 \qquad \partial_r\widehat\psi\big|_{\Circle}=(a-c)\ell^2 N .
\]
Indeed, in the product indexed by $j,k$ the radial powers before and
after harmonic extension are $2+n(j+k)$ and $n|j-k|$, respectively.
Consequently $\mathcal R$ is the projection off the mean of
\begin{equation}\label{eq:constant-bern-expansion}
 2L^{3/2}\frac{1+n\Re(wd'/d)}{|d|}
    +r\frac{N^2}{|d|^2}-q|P|^2,\qquad
 r=\frac{(a-c)^2}{S},\quad q=\frac{c^2}{S}.
\end{equation}

In the rest of the calculation $c=c_0$ and $a=a_0$, so that
$r=(n+1)/n$ and $q=(n-1)^2r$. At order $u^2$ the products of the
first harmonic have only the constant and second harmonics. The mean
is projected out, and the linearisation is invertible on the remaining
modes other than $n$. Thus
\[
 P=1+uw+v u^2w^2+O(u^3),\qquad
 d=1+Auw+B u^2w^2+O(u^3),
 \qquad A=n+1,\quad B=(2n+1)v .
\]
Here $A,B$ are used only in this calculation. The terms of order
$u^3$ in $P$ that have been omitted have zero first harmonic. They
enter the cubic coefficient only through the diagonal linearisation,
and hence make no contribution to the first harmonic of that
coefficient.

For clarity we give the details of the two coefficients we need.
With $P$ truncated after its quadratic term, we have
\[
 \begin{aligned}
 L&=1+A u^2+O(u^4),\\
 N&=1+2u e_n+(A+2v e_{2n})u^2+2Avu^3e_n+O(u^4),\\
 d^{-1/2}&=1-\tfrac12 Auw+(\tfrac38 A^2-\tfrac12 B)u^2w^2+O(u^3).
 \end{aligned}
\]
Using $|d|^{-1}=d^{-1/2}\overline{d^{-1/2}}$, the contributions
of the three terms of \eqref{eq:constant-bern-expansion}, in their
order of appearance, are
\[
 \begin{array}{c|c}
  u^2 e_{2n} & u^3 e_n\\ \hline
  2(2n-1)(B-3A^2/4) &
    (3n-1)A(3A^2/4-B)+3(n-1)A^2\\
  r(4v+2n^2-2B) & r\bigl(4v+2(n-1)B-2An^2\bigr)\\
  -2qv & -2qv .
 \end{array}
\]
The sum of the first column must vanish by the equation for $W$.
Solving for $v$ and substituting in the sum $Q_n$ of the second
column gives
\begin{equation}\label{eq:constant-cubic}
 \begin{aligned}
 v&=\frac{(n+1)(6n^2-n-3)}{4(3n^2-n-1)},\\
 Q_n&=\frac{(n+1)^2(n-1)(-9n^3+24n^2-5n-6)}{4(3n^2-n-1)}.
 \end{aligned}
\end{equation}
In particular $Q_2=2$ and $Q_n<0$ for $n\geq3$.

Recall that $G$ is obtained by dividing the first harmonic by $u$.
By evenness and \eqref{eq:reduced-symbol}, there is a real analytic
function $H$ with $H(c_0,0)=Q_n$ such that
\[
 G(c,a_0,(n+1)u)=-\frac{2n}{S}(c-c_0)^2+u^2 H(c,u^2).
\]
For $n\geq3$ both terms have the same sign when non-zero, which
proves the first assertion. For $n=2$, $H$ is positive near $(c_0,0)$.
The equations
\[
 c-c_0=\pm u\sqrt{\frac{S}{2n}H(c,u^2)}
\]
each determine a unique analytic function of $u$. Substituting
$u=t/3$ gives \eqref{eq:double-two}. Changing the sign of $u$
interchanges the two equations, so the last assertion follows from
\eqref{eq:half-turn}.
\end{proof}

\subsection{Small closed curves}

\begin{proof}[\normalfont\bfseries Proof of theorem~\ref{th:small-loop}]
Write $\bar c=(n-1)a/n$ and use $u=t/(n+1)$ as in the proof of
proposition~\ref{prop:constant-double}. By \eqref{eq:reduced-symbol},
\eqref{eq:constant-symbol} and evenness in $u$,
\begin{align*}
 G(c,a,(n+1)u)&=\frac{2\mathcal D_n}{nS}
 -\frac{2n}{S}(c-\bar c)^2+u^2 H(c,a,u^2),\\
 \mathcal D_n&=(n-1)\{n(n+1)S-a^2\}.
\end{align*}
Here $H$ is real analytic and, by \eqref{eq:constant-cubic},
$H(c_0,a_0,0)=Q_n<0$ at either double root. The map
\[
 (c,a,u)\longmapsto(c,a,y),\qquad y=u\sqrt{-H(c,a,u^2)},
\]
is therefore a real analytic diffeomorphism between neighbourhoods of
$(c_0,a_0,0)$. It preserves the sign of the amplitude. For fixed $a$ the
reduced equation becomes
\begin{equation}\label{eq:loop-ellipse}
 \frac{2n}{S}(c-\bar c)^2+y^2=y_*^2,\qquad
 y_*=\sqrt{\frac{2\mathcal D_n}{nS}} .
\end{equation}
The two semi-axes are $\sqrt{\mathcal D_n}/n$ and $y_*$. Both tend to
zero as $a\to a_0$, and $\bar c\to c_0$. Thus, upon choosing
$\varepsilon_n$ in \eqref{eq:loop-range} sufficiently small, the entire
ellipse is in the range of the change of variables, for either sign of $a$.

Invert this change of variables and put $t=(n+1)u$. Lemma~\ref{lem:local-reduction}
gives $h=h(c,a,t)$ and hence $Z=Z_h$. The lift is one-to-one and regular,
since we recover $c$ and $u$ analytically from $(Z,c)$ by retaining $c$ and
taking $u=[\log|Z'|]_n/(n+1)$. It gives a simple closed analytic curve,
which shrinks to the stated point by continuity. The only points with
$t=0$ are the ends of the horizontal diameter, where $c=c_n^\pm$.
At both points theorem~\ref{th:2d} gives local uniqueness of the
bifurcating curve. Away from them the two signs of $y$ give two graphs
over $c_n^-<c<c_n^+$. The symmetry assertions follow from
lemma~\ref{lem:local-reduction} and \eqref{eq:half-turn}.
Consequently the analytic continuation from either disk traverses the
same closed curve, as asserted.
\end{proof}

\begin{figure}[htbp]
\centering
\begin{tikzpicture}[font=\small,>=stealth]
  \foreach \panel/\shiftx in {1/0,2/7.55}{
    \begin{scope}[xshift=\shiftx cm]
      \draw[->,black!70] (-3.12,0)--(3.12,0) node[right] {$c$};
      \draw[->,black!70] (0,-1.48)--(0,1.72)
          node[above] {\ifnum\panel=1 $y$\else $|y|$\fi};
      \draw[black!55] (-.07,1.06)--(.07,1.06);
      \node[above left] at (-.04,1.08) {$y_*$};
      \draw[linkblue,very thick] (2.22,0)
           arc[start angle=0,end angle=180,x radius=2.22cm,y radius=1.06cm];
      \ifnum\panel=1
        \draw[headingred,very thick,dashed] (-2.22,0)
           arc[start angle=180,end angle=360,x radius=2.22cm,y radius=1.06cm];
      \fi
      \fill (-2.22,0) circle[radius=1.7pt] node[below left] {$c_n^-$};
      \fill ( 2.22,0) circle[radius=1.7pt] node[below right] {$c_n^+$};
      \node[below right] at (0,0) {$\bar c$};
      \node at (0,-1.90) {\ifnum\panel=1 (a) Signed amplitude\else
          (b) Up to rotation\fi};
    \end{scope}
  }
\end{tikzpicture}
\caption{The closed curve of theorem~\ref{th:small-loop} at fixed vorticity.
The axes in \eqref{eq:loop-ellipse} have been rescaled. The solid and dashed
arcs in (a) represent waves differing by a rotation through $\pi/n$.
They give the single arc in (b). The two dots denote circular drops.}
\label{fig:loop}
\end{figure}
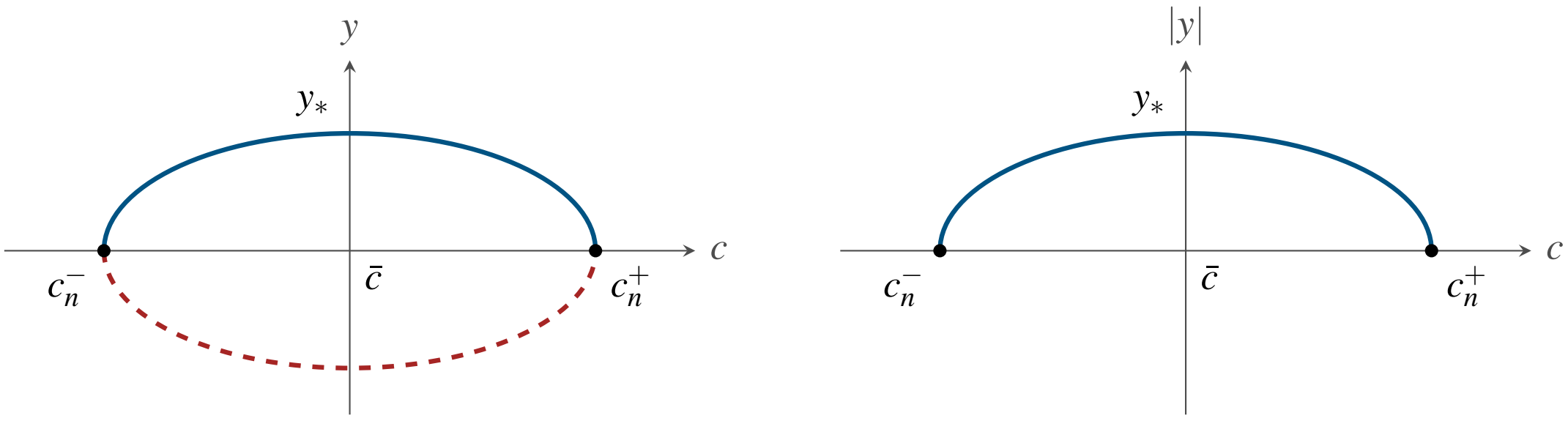

The two circular solutions in figure~\ref{fig:loop} represent the same velocity field $x\mapsto aJx$ in the
inertial frame. They are distinguished by the speed of the bifurcating wave.
Upon identifying profiles which differ by a rotation, and retaining the wave
speed, we obtain a single arc between the two circles. For a related result
on periodic gravity waves in two layers with different constant vorticities,
see Fan, Mao and Wang~\cite{FMW}.

\section{Continuation of the waves}\label{sec:global2}

We continue the curves of theorem~\ref{th:2d} under the assumptions
\eqref{eq:gap} and \eqref{eq:separation}. We first prove compactness with
bounds on the speed and the conformal factor. The estimates which allow us
to dispense with one or the other of these bounds are different in the
two parts of the paper.

\subsection{Local compactness of the solution set}

\begin{lemma}\label{lem:conf-compact}
Suppose that $\mathcal F(c,h)=0$ and
\begin{equation}\label{eq:conf-global-bounds}
 |c|+\|h\|_{L^\infty(\Circle)}\leq M .
\end{equation}
Then, for every $0<\beta<1$,
\begin{equation}\label{eq:conf-global-strong}
 \|h\|_{C^{1,\beta}(\Circle)}\leq C(M,\beta,a,\mu,R,\sigma).
\end{equation}
In particular, this estimate requires no uniform lower bound on the chord--arc constant of $Z$.
\end{lemma}

\begin{proof}
The harmonic function $\Re g$ is bounded by $M$ in absolute value. It follows from
\eqref{eq:conformal-area} that
\[
 Re^{-2M}\leq |Z'|\leq Re^{2M}\quad\text{on }\overline\Disk .
\]
Conversely, upper and positive lower bounds on $s$ give a bound on $h$, since $h=\log
s-\mean{\log s}$. We also have a bound on $|Z|$ as $Z(0)=0$.

Testing \eqref{eq:conformal-pullback} against $\widehat\psi$ and applying
\eqref{eq:coercivity}, we obtain a uniform $H^1_0(\Disk)$ bound. In two dimensions this
gives a bound in $L^p(\Disk)$ for every finite $p$. Since
\[
 \Delta\widehat\psi=|Z'|^2\big(2(a-c)+\mu\widehat\psi\big),
\]
the $W^{2,p}$ estimate with $p>2/(1-\beta)$ gives a uniform $C^{0,\beta}$ bound for
$\partial_r\widehat\psi$ on the circle. In particular, \eqref{eq:mean-B} bounds $B$, and
\eqref{eq:weighted} bounds $|D_\theta|h$ in $L^\infty$.

Now $\partial_\theta h=-\mathcal H(|D_\theta|h)$. Boundedness of $\mathcal H$ on $L^p$ gives
a $W^{1,p}$ bound for $h$ for $1<p<\infty$, and hence a $C^{0,\beta}$ bound. Consequently
$s$ and $1/s$ are bounded in $C^{0,\beta}$. Returning to \eqref{eq:weighted} we obtain the
same bound for $|D_\theta|h$. One more application of the Hilbert transform proves
\eqref{eq:conf-global-strong}.
\end{proof}

\subsection{Continuation of the local curves}

For $N\in\mathbb N$ put
\begin{equation}\label{eq:conf-global-exhaustion}
 Q_N=\{(c,h)\in\R\times X: |c|+\|h\|_X\leq N,\quad\chi(Z_h)\geq 1/N\}.
\end{equation}
These are closed bounded sets whose union is $\R\times\mathcal U$. By
lemma~\ref{lem:conf-compact} with $\alpha<\beta<1$, the set of solutions in each $Q_N$ is
compact. Indeed, the compact embedding into $X$ gives a convergent subsequence, and the
lower bound on $\chi$ ensures that the limit still belongs to the domain of $\mathcal F$.

\begin{theorem}\label{th:conf-global}
Fix $a$ and $\mu$ satisfying \eqref{eq:gap} and \eqref{eq:separation}. Let
$n\in m\mathbb N$, $\mathcal D_n>0$ and $c_*=c_n^\pm$. The local curve of
theorem~\ref{th:2d} has a global continuation $(c_t,h_t)$, $t\in\R$, in
$\R\times\mathcal U$. It is unique up to reparametrisation in the sense of
analytic continuation and is locally real analytic after reparametrisation.
Either it is periodic or it eventually leaves each $Q_N$ as $|t|\to\infty$.
Put $Z_t=Z_{h_t}$.

More precisely, suppose $|t_k|\to\infty$ on a non-periodic curve and
\[
 \sup_k\big(|c_{t_k}|+\|h_{t_k}\|_{L^\infty}\big)<\infty.
\]
Then $\chi(Z_{t_k})\to0$. A subsequence of the maps converges in
$C^{2,\alpha}(\overline\Disk)$ to a map univalent in $\Disk$ whose boundary is a regular
immersion. At every multiple point precisely two arcs meet, with opposite unit tangents.
\end{theorem}

\begin{proof}
We apply the analytic global bifurcation theorem of Constantin, Strauss and
V\u{a}rv\u{a}ruc\u{a} \cite{CSV} in the form stated in \cite[theorem~5.1]{MW}. The trivial
solutions are $(c,0)$. The Fredholm property and analyticity follow from
lemma~\ref{lem:map}. The one-dimensional kernel and the transversality condition were
verified in section~\ref{sec:local}, and \eqref{eq:conf-global-exhaustion} gives the
compactness required by the global theorem. Thus the continued curve either closes up or
eventually leaves every $Q_N$ as $|t|\to\infty$.

Under the additional bound in the statement, lemma~\ref{lem:conf-compact} gives convergence
of a subsequence in $X$. Hence the maps converge in $C^{2,\alpha}(\overline\Disk)$ by
\eqref{eq:conformal-area}. The derivative of the limiting map $Z_*$ is bounded away from
zero, and Hurwitz's theorem gives univalence in the open disk. Escape from all the $Q_N$
forces $\chi(Z_{t_k})\to0$. Thus $\chi(Z_*)=0$, and since the quotient in
\eqref{eq:chord-arc} has positive diagonal values, two distinct boundary points have the
same image.

At each such point the map is a local diffeomorphism up to the boundary. The images of two
small, disjoint interior half-neighbourhoods are disjoint by univalence. Their inward
tangent half-planes must therefore have disjoint interiors. Indeed, a direction strictly
inside both half-planes would give a short segment lying in both images. The half-planes
must be opposite, so the oriented tangents are opposite as well. There cannot be a third
preimage, since its inward half-plane would overlap one of the first two.
\end{proof}

\begin{proposition}\label{prop:return}
The continuation of the non-trivial local branch at $c_n^\pm$ in
theorem~\ref{th:conf-global} has $n$-fold rotational symmetry throughout. The only possible return to the trivial family at a different speed is at
$c_n^\mp$. If $a=0$, even this return is impossible.
\end{proposition}

\begin{proof}
By lemma~\ref{lem:local-reduction}, $h_t(\cdot+2\pi/n)-h_t$ vanishes on an open interval
about $t=0$. It vanishes along the entire curve by the identity theorem in successive local
analytic parametrisations. Thus the whole curve lies in $X_n$. On this space the shift
$h(\theta)\mapsto h(\theta+\pi/n)$ is an involution which commutes with the equation. By
\eqref{eq:half-turn} it interchanges the two local half-curves. Uniqueness of analytic
continuation in theorem~\ref{th:conf-global} shows that the two continued halves are
likewise interchanged, up to reparametrisation. In terms of the Riemann map this is the
transformation $Z(z)\mapsto e^{-i\pi/n}Z(e^{i\pi/n}z)$.

The identity theorem also shows that no open subarc can consist of disks. At any return to
the trivial family the linearisation is therefore singular. Let $j$ be the unique critical
mode there. By lemma~\ref{lem:local-reduction}, nearby non-circular solutions have first
non-zero Fourier coefficient at $j$. Since they have $n$-fold symmetry, $n$ divides $j$. But
their $j$-fold symmetry also extends to the whole curve by analyticity. Applying this at the
initial tangent $e_n$ shows that $j$ divides $n$. Thus $j=n$.

When $a=0$, a solution with $c=0$ has $\psi=0$ and constant curvature. By symmetry and the
area constraint it is the centred disk. The linearisation there is invertible, so the curve
cannot pass through this solution. Its speed has constant sign, whereas $c_n^-$ and $c_n^+$
have opposite signs.
\end{proof}

\section{The speed along a curve of waves}\label{sec:speed}

Throughout this section $\mu=0$ and $a$ is fixed. Can the speed become
unbounded along one of the curves of theorem~\ref{th:conf-global} while
$\log|Z'|$ stays bounded in $C^{0,\gamma}$ for some $1/2<\gamma<1$?
We first show that the only possible limit of the profiles is a circle. To rule out this limit we shall also need to know which
Fourier modes can occur in such a wave.

\subsection{The pressure and the limiting circle}

For a function $f$ on $\Circle$ put
\[
 [f]_{\dot H^{1/2}}^2=\int_\Disk|\nabla\mathcal P f|^2\dd A ,
\]
where $\mathcal P f$ is its harmonic extension.

\begin{proposition}\label{prop:large-speed}
Let $1/2<\gamma<1$. Every solution with $\|h\|_{C^{0,\gamma}(\Circle)}\leq M$ satisfies
\begin{equation}\label{eq:fast}
 |c|\,[\,|Z|^2\,]_{\dot H^{1/2}}\leq C(M,\gamma,a,R,\sigma).
\end{equation}
Consequently, if $|c_k|\to\infty$ along such a sequence of solutions, then
$Z_k\to Rz$ in $C^{1,\beta}(\overline\Disk)$ and $h_k\to0$ in
$C^{0,\beta}(\Circle)$ for every $0<\beta<\gamma$.
\end{proposition}

\begin{proof}
We use the equations in the inertial frame. The second moment $\int_{D_t}|x|^2\dd x$ is
independent of time, since $D_t$ rotates. Differentiating twice along particle paths and
using incompressibility gives, at time zero,
\[
 0=\int_D |u|^2\dd x-\int_D x\cdot\nabla p\dd x,\qquad
 \int_D |u|^2\dd x+2\int_D p\dd x=\sigma L .
\]
In the second equality we used $p=\sigma\kappa$ and $\int_{\partial D}\kappa\,x\cdot\nu\dd
s=L$. Taking the divergence of the Euler equation, we obtain
\[
 \Delta p=-\operatorname{tr}\big((Du)^2\big)
     =2a^2-\left|\tfrac12(Du+Du^{\mathsf T})\right|^2\leq 2a^2 ,
\]
since the skew part of $Du$ is $aJ$. Thus $p-a^2|x|^2/2$ is superharmonic.

The assumed bound on $h$ controls $Z'$ and $1/Z'$ in
$C^{0,\gamma}(\overline\Disk)$ by \eqref{eq:conformal-area}. In particular
$L$ and $\max|Z|$ are bounded. We have no pointwise bound on the curvature.
It suffices, however, to estimate the integral of the pressure from below.
Let $s=|Z'|$ on $\Circle$, $\Lambda=|D_\theta|$ and put
\[
 f=\frac{\sigma(1+\Lambda h)}{s}-\frac{a^2}{2}|Z|^2,\qquad
 w=\partial_r\widehat T\big|_\Circle .
\]
By the boundary condition and the minimum principle,
$p\circ Z-a^2|Z|^2/2\geq\mathcal P f$ in $\Disk$. Since
$\Delta\widehat T=|Z'|^2$ and $\widehat T=0$ on $\Circle$, Green's formula gives
\begin{equation}\label{eq:pressure-average}
 \int_D p\dd x\ \geq\int_\Disk(\mathcal P f)|Z'|^2\dd A
 =\int_0^{2\pi} f w\dd\theta .
\end{equation}
The Schauder estimate on the disk bounds $w$ in $C^{1,\gamma}$.
The only term requiring attention is
\[
 \left|\int_0^{2\pi}(\Lambda h)\frac{w}{s}\dd\theta\right|
 \leq [h]_{\dot H^{1/2}}[w/s]_{\dot H^{1/2}}\leq C .
\]
The first inequality follows by taking the Dirichlet integral of the two
harmonic extensions. For the second, the difference quotient integral for
$H^{1/2}(\Circle)$ is bounded on bounded subsets of $C^{0,\gamma}$, since
$\int_0^\pi r^{2\gamma-2}\dd r<\infty$. It follows from
\eqref{eq:pressure-average} and the second moment identity that
$\int_D|u|^2\dd x\leq C$.

At time zero, $u=J\nabla(\psi+c|x|^2/2)$. By conformal invariance and the Dirichlet principle,
\[
 \frac{c^2}{4}[\,|Z|^2\,]_{\dot H^{1/2}}^2
 \leq\int_\Disk\left|\nabla\big(\widehat\psi+\tfrac c2|Z|^2\big)\right|^2\dd A
 =\int_D|u|^2\dd x .
\]
This proves \eqref{eq:fast}.

The maps $Z_k$ are bounded in $C^{1,\gamma}$ and their derivatives are
bounded away from zero. Every subsequence has a further subsequence converging in
$C^{1,\beta}$ to a map $Z_*$
which is univalent in $\Disk$ by Hurwitz's theorem. By \eqref{eq:fast}, $|Z_*|$ is constant
on $\Circle$, and this constant is positive by the area constraint. Since $Z_*(0)=0$ and
$Z_*'(0)>0$, the quotient $Z_*(z)/z$ extends to a non-vanishing holomorphic function in
$\Disk$, continuous and non-zero on $\overline\Disk$. The maximum principle applied to
$\log|Z_*(z)/z|$ shows that $Z_*(z)/z$ is constant. Normalisation and area give $Z_*(z)=Rz$.
This identifies the limit of the whole sequence. The formula
$h_k=\log|Z_k'|-\mean{\log|Z_k'|}$ gives the last assertion.
\end{proof}

\begin{remark}
If the stronger bound $\|h_k\|_X\leq M$ is available, the same argument and
compactness in $C^{2,\beta}$ give $Z_k\to Rz$ in $C^{2,\beta}(\overline\Disk)$
for every $0<\beta<\alpha$. Neither conclusion requires a lower bound on
$\chi(Z_k)$.
\end{remark}

\subsection{The equation near a circle at large speed}

Write $\Lambda=|D_\theta|$ and denote the $C^{0,\beta}(\Circle)$ norm by
$\|\,\cdot\,\|_\beta$, $0<\beta<1$. In the rest of this section we use
\begin{equation}\label{eq:scaled-speed}
 d=\frac{(c-a)^2}{S},\qquad e=\frac{2ac-a^2}{S},\qquad
 \mathcal G(c,h)=\Lambda\mathcal F(c,h).
\end{equation}
In particular $c^2/S=d+e$ and $e=O(\sqrt d)$ as $|c|\to\infty$.
By \eqref{eq:conformal-spectrum} and \eqref{eq:constant-symbol},
\begin{equation}\label{eq:fast-linear}
 \mathcal G(c,h)=L_ch+N_c(h),\qquad
 L_c(k)=\frac{k^2-dk-1-e}{k+1}\quad(k\in m\mathbb N),
\end{equation}
where $L_c$ is the linearisation at $h=0$ and $L_c(k)$ denotes its symbol.
We use the same notation for the even extension of the symbol to negative
frequencies.

Here it is useful that the derivative of $h$ occurs only in the linear term.
Indeed, by \eqref{eq:weighted} and \eqref{eq:mean-B},
$\mathcal G(c,h)-\Lambda h=1+(\mathcal Q-Bs)/\sigma$ is a sum of three
analytic functions of $h$ with coefficients $1,d,e$. These functions are
defined on a fixed ball about zero in the real mean-zero space $C^{0,\beta}$,
without imposing evenness. To see this, \eqref{eq:conformal-area} gives $Z'$
in $C^{0,\beta}$, and the solution of $\Delta\widehat T=|Z'|^2$ with zero
boundary values depends analytically on $h$ in $C^{2,\beta}(\overline\Disk)$.
Now use $\widehat\psi=2(a-c)\widehat T$ and $s=\ell e^h$.
In particular, for $d\geq1$ we can write
\[
 N_c(h)=B_c(h,h)+E_c(h),
\]
where $B_c$ is symmetric bilinear and, with $\eta=\|h\|_\beta+\|g\|_\beta$,
\begin{equation}\label{eq:nonlinear-speed}
 \begin{aligned}
 \|B_c(h,g)\|_\beta&\leq Cd\|h\|_\beta\|g\|_\beta,\\
 \|E_c(h)-E_c(g)\|_\beta&\leq Cd\,\eta^2\|h-g\|_\beta,\\
 \|N_c(h)-N_c(g)\|_\beta&\leq Cd\,\eta\|h-g\|_\beta .
 \end{aligned}
\end{equation}
These bounds follow from Taylor's formula on a smaller ball, with $C$
independent of $c$. All the maps commute with translations of $\theta$,
since translating $h$ by $\tau$ replaces $Z(z)$ by
$e^{-i\tau}Z(e^{i\tau}z)$. Thus, on complexifying $B_c$, its value on
$e^{ik\theta}$ and $e^{il\theta}$ has frequency $k+l$ if it is non-zero.

Let $r$ and $r_-$ be the larger and smaller roots of $x^2-dx-1-e=0$.
For $d$ large,
\begin{equation}\label{eq:fast-root}
 r=d+O(d^{-1/2}),\qquad r_-=O(d^{-1/2}).
\end{equation}
Take a smooth function $\phi$ supported in $(4/5,6/5)$, equal to one on
$[9/10,11/10]$. Write $P=\phi(\Lambda/d)$ and $Q=I-P$. For an integer
$j\in m\mathbb N$ denote the average over the rotations through multiples
of $2\pi/j$ by
\[
 A_jh(\theta)=\frac1j\sum_{\ell=0}^{j-1}h(\theta+2\pi\ell/j).
\]
This is a contraction in $\|\,\cdot\,\|_\beta$ and retains precisely the
frequencies divisible by $j$. We shall use the operator
\begin{equation}\label{eq:choice-A}
 A=\begin{cases}
 A_j,& |r-j|<m/4\ \text{for some }j\in m\mathbb N,\\
 0,& \operatorname{dist}(r,m\mathbb N)\geq m/4 .
 \end{cases}
\end{equation}
There is at most one such $j$.

\begin{lemma}\label{lem:mult-speed}
Let $0<\beta<\gamma<1$. For all sufficiently large $d$ and all mean-zero
$2\pi/m$-periodic functions we have
\begin{align}
 \|Pf\|_\beta&\leq C\|f\|_\beta,\qquad
 \|Pf\|_\beta\leq C d^{\beta-\gamma}\|f\|_\gamma ,
 \label{eq:band-est}\\
 \|QL_c^{-1}f\|_\beta&\leq C d^{-1}\|f\|_\beta,\qquad
 \|(I-A)L_c^{-1}f\|_\beta\leq C\|f\|_\beta .
 \label{eq:inverse-est}
\end{align}
The inverse multipliers are taken to be zero on the frequencies removed
by the respective numerators. The constants are independent of $c$.
\end{lemma}

\begin{proof}
Use the full Fourier series on $\Circle$ for the kernel of $P$, restricting
the operator to $2\pi/m$-periodic functions afterwards. This kernel has
mean zero and, for $|\theta|\leq\pi$, is bounded by
$C_N d(1+d|\theta|)^{-N}$ for each positive integer $N$. Its derivative has
the same bound with $d^2$ in place of $d$. Indeed, the sum of the absolute
values of the $N$th differences of the symbol is $O(d^{1-N})$, and for
the differentiated kernel it is $O(d^{2-N})$. Summation by parts gives
the asserted bounds. The first estimate of \eqref{eq:band-est} follows
by convolution. Subtracting $f(\theta)$ under the integral gives
$\|Pf\|_\infty\leq Cd^{-\gamma}\|f\|_\gamma$ and
$\|\partial_\theta Pf\|_\infty\leq Cd^{1-\gamma}\|f\|_\gamma$.
Interpolation gives the second estimate.

For $k\geq2$ we have
\[
 \frac{1-\phi(k/d)}{L_c(k)}
 =\frac{1-\phi(k/d)}{k-r}
  \left(1+\frac{1+r_-}{k-r_-}\right).
\]
The second factor is the identity plus a multiplier with uniformly
square summable coefficients on $|k|\geq2$. Its convolution kernel apart
from the identity is therefore bounded in $L^1(\Circle)$. For the first
factor put $b_k=(1-\phi(|k|/d))/(|k|-r)$ on $\mathbb Z$, extended by
zero near $|k|=r$. Off the interval where $\phi=1$ the denominator
has absolute value at least a fixed multiple of $d+|k|$. Consequently
\[
 \|b\|_{\ell^2}\leq Cd^{-1/2},\qquad
 \|(b_{k+1}-b_k)_k\|_{\ell^2}\leq Cd^{-3/2}.
\]
For the latter bound use $|b_{k+1}-b_k|\leq C(d+|k|)^{-2}$.
If $K$ is the kernel with coefficients $b_k$, the Cauchy--Schwarz
inequality with weight $1+d^2|e^{i\theta}-1|^2$ and Parseval's identity give
\[
 \|K\|_{L^1}\leq C d^{-1/2}
 \left(\|b\|_{\ell^2}+d\|(b_{k+1}-b_k)_k\|_{\ell^2}\right)\leq C/d .
\]
This proves the first assertion of \eqref{eq:inverse-est}.

Finally $|L_c(k)|\geq C^{-1}|k-r|$ for $k\geq2$ by \eqref{eq:fast-root}.
On the positive frequencies in $m\mathbb N$ retained by $I-A$ we have
$|k-r|\geq m/4$. The sum of $|k-r|^{-2}$ over these frequencies is bounded
independently of $r$, by their spacing. Extending the reciprocal symbol
by zero at the omitted frequencies gives a uniformly bounded $L^2$
kernel, hence an $L^1$ kernel. Convolution with an $L^1$ kernel bounds
the H\"older seminorm as well as the supremum norm.
\end{proof}

\subsection{Rotational symmetry at large speed}

We now use the fact that the intervals supporting $P$ are separated from
all their pairwise sums. This gives a second power of the small amplitude
in the estimate below.

\begin{lemma}\label{lem:extra-symmetry}
Fix $1/2<\gamma<1$ and $0<\beta<\min\{\alpha,\gamma-1/2\}$. There are
$d_0>0$ and $\delta>0$ such that any solution in $\R\times\mathcal U$
satisfying
\begin{equation}\label{eq:open-small}
 d>d_0,\qquad \|h\|_\beta+d\|h\|_\beta^2<\delta
\end{equation}
satisfies $h=Ah$, with $A$ given by \eqref{eq:choice-A}. Moreover, for
each $M>0$ all solutions with $\|h\|_\gamma\leq M$ and $|c|$ sufficiently
large satisfy \eqref{eq:open-small}.
\end{lemma}

\begin{proof}
Put $b=\|h\|_\beta$. For $d$ large and $b$ small, the equation
$L_ch=-N_c(h)$, \eqref{eq:nonlinear-speed} and \eqref{eq:inverse-est}
give
\begin{equation}\label{eq:outside-band}
 \|Qh\|_\beta\leq C b^2 .
\end{equation}
We first check the last assertion. If $|c|\to\infty$ and
$\|h\|_\gamma\leq M$, then $b\to0$ by proposition~\ref{prop:large-speed}.
Writing $h=Ph+Qh$ and using \eqref{eq:band-est}, we get
\[
 b\leq CM d^{\beta-\gamma}+Cb^2,\qquad
 db^2=O(d^{1+2\beta-2\gamma})=o(1).
\]
Here we absorbed $Cb^2$ into the left-hand side of the first inequality.
This proves \eqref{eq:open-small} for any prescribed $d_0$ and $\delta$
once the speed is sufficiently large.

Suppose now that \eqref{eq:open-small} holds. Set $g=Ah$ and $v=h-g$.
If $A=A_j$, the function $g$ is $2\pi/j$-periodic and so is $N_c(g)$.
If $A=0$, then $N_c(g)=0$. In either case
\begin{equation}\label{eq:transverse-speed}
 L_cv=-(I-A)\{N_c(h)-N_c(g)\}.
\end{equation}
All the multipliers commute. Since $\|g\|_\beta\leq b$, the first
estimate of \eqref{eq:inverse-est} gives
\[
 \|Qv\|_\beta\leq C b\|v\|_\beta,\qquad
 \|Qg\|_\beta\leq\|Qh\|_\beta\leq Cb^2 .
\]
If $4d/5<|k|,|l|<6d/5$, then either $|k+l|<2d/5$ or $|k+l|>8d/5$.
The translation property of $B_c$ therefore gives
\[
 P B_c(Pv,P(h+g))=0 .
\]
This is an identity for trigonometric polynomials. By bilinearity the
remaining terms of $P B_c(v,h+g)$ contain either $Qv$ or $Q(h+g)$.
Consequently \eqref{eq:nonlinear-speed} yields
\begin{align*}
 \|P(N_c(h)-N_c(g))\|_\beta
 &\leq Cd\bigl(b\|Qv\|_\beta+\|v\|_\beta\|Q(h+g)\|_\beta
                  +b^2\|v\|_\beta\bigr)\\
 &\leq Cd b^2\|v\|_\beta .
\end{align*}
Applying the second estimate of \eqref{eq:inverse-est} to the part of
\eqref{eq:transverse-speed} selected by $P$, we conclude that
\[
 \|v\|_\beta\leq\|Qv\|_\beta+\|Pv\|_\beta
             \leq C(b+db^2)\|v\|_\beta .
\]
Choose $\delta$ so that $C\delta<1$. This proves $v=0$.
\end{proof}

\begin{proposition}\label{prop:branch-speed}
Let $\mu=0$ and fix $a$. Let $(c_t,h_t)$ be the continuation in
theorem~\ref{th:conf-global} of the non-trivial local branch bifurcating at
$c_n^\pm$, where $\mathcal D_n>0$. Then, for every $1/2<\gamma<1$,
\begin{equation}\label{eq:branch-speed}
 |c_{t_k}|\longrightarrow\infty
 \quad\Longrightarrow\quad
 \|h_{t_k}\|_{C^{0,\gamma}(\Circle)}\longrightarrow\infty .
\end{equation}
\end{proposition}

\begin{proof}
Otherwise there is a subsequence on which $\|h_{t_k}\|_\gamma$ is bounded.
Increase $d_0$ in lemma~\ref{lem:extra-symmetry} so that $r>n+m$ when
$d>d_0$. By the lemma, \eqref{eq:open-small} holds at all sufficiently
large indices of this subsequence. Crucially, these are strict inequalities
in $\R\times X_m$. They hold throughout a neighbourhood of any one of
these points. Every solution in this neighbourhood is either a circle or
has period $2\pi/j$ for some $j>n$. In both cases $[h]_n=0$. Hence this
coefficient vanishes on an open subarc and, by the identity theorem in
successive local analytic parametrisations, on the entire curve.
On the initial local arc, however, let $s$ denote the amplitude in
\eqref{eq:local-reduction} and write $h_{\rm loc}(s)=s e_n+W(c(s),a,s)$.
Since $[W]_n=0$, we have
\[
 \left.\frac{\mathrm d}{\mathrm ds}[h_{\rm loc}(s)]_n\right|_{s=0}=1,
\]
a contradiction.
\end{proof}

\begin{proof}[\normalfont\bfseries Proof of theorem~\ref{th:constant}]
For $\mu=0$, \eqref{eq:separation} holds and $\mathcal D_n>0$ by hypothesis.
Apply theorem~\ref{th:conf-global} at $c_n^\pm$ and set $Z_t=Z_{h_t}$.
Lemma~\ref{lem:chart} and \eqref{eq:torsion}--\eqref{eq:conformal-compact}
give solutions of the prescribed area. Proposition~\ref{prop:return}
gives the symmetries and the assertion about returns. The first variation
in lemma~\ref{lem:disk-linearisation} and \eqref{eq:local-expansion} give
\eqref{eq:main-tangent}. Theorem~\ref{th:planar-analytic} gives analyticity
of the interfaces. By the mean value property for $\log|Z_t'|$,
\[
 h_t=\log|Z_t'|-\mean{\log|Z_t'|}
     =\log\bigl(|Z_t'|/Z_t'(0)\bigr).
\]
Thus \eqref{eq:main-speed} is precisely proposition~\ref{prop:branch-speed}.

Suppose that the curve is non-periodic and that the sum in
\eqref{eq:constant-alternative} stays bounded for some $1/2<\gamma<1$
along $|t_k|\to\infty$. Letting the angles in \eqref{eq:chord-arc}
approach one another gives $\min|Z_{t_k}'|\geq\chi(Z_{t_k})$. Thus
$h_{t_k}=\log|Z_{t_k}'|-\mean{\log|Z_{t_k}'|}$ is bounded in
$C^{0,\gamma}$. Proposition~\ref{prop:branch-speed} bounds the speeds.
Theorem~\ref{th:conf-global} now gives $\chi(Z_{t_k})\to0$, a contradiction.
\end{proof}

\begin{corollary}\label{cor:constant-contact}
On a non-periodic curve of theorem~\ref{th:constant}, let $|t_k|\to\infty$
and suppose $\|h_{t_k}\|_{C^{0,\gamma}}$ stays bounded for some
$1/2<\gamma<1$. Then the speeds are bounded and $\chi(Z_{t_k})\to0$.
A subsequence of $Z_{t_k}$ converges in $C^{2,\alpha}(\overline\Disk)$ to a map
univalent in $\Disk$ whose boundary is a regular immersion with at least
one double point. At each multiple point exactly two arcs meet with
opposite unit tangents.
\end{corollary}

\begin{proof}
Combine proposition~\ref{prop:branch-speed} with theorem~\ref{th:conf-global}.
\end{proof}

\subsection{The speed on a connected set}

The analytic identity theorem used above does not apply to a connected
component. For that purpose we use instead the gaps between consecutive
frequencies in $m\mathbb N$.

\begin{lemma}\label{lem:connected-speed}
Let $\mu=0$ and fix $a$ and $m$. Consider a family of solutions
in $\R\times\mathcal U$ whose speeds form an interval. Suppose that each
circular drop in the family is critical in $X_m$. If $\|h\|_{C^{0,\gamma}}$ is bounded on the family for
some $1/2<\gamma<1$, then the speeds are bounded there.
\end{lemma}

\begin{proof}
If the interval of speeds were unbounded, it would contain a half-line. By \eqref{eq:fast-root}, $r(c)$ is continuous
for large $|c|$ and tends to infinity in either direction. We could
therefore choose speeds on this half-line with $|c|\to\infty$ and
$r(c)=m(k+1/2)$ for integers $k\to\infty$. By \eqref{eq:choice-A} and
lemma~\ref{lem:extra-symmetry} every member of the family at these speeds
is a circle. But neither root in \eqref{eq:fast-root} belongs to
$m\mathbb N$ there. By \eqref{eq:fast-linear} these circles are regular
points of the trivial family, a contradiction.
\end{proof}

\section{Self-contact of rigidly rotating drops}\label{sec:rigid}

We now consider the case in which the particles of the fluid rotate with
the wave. Thus $a=c$, and by \eqref{eq:2d} we have $\psi=0$. In particular,
as we vary the wave speed we also vary the vorticity $2c$ of the fluid.
For this problem we can describe the limiting wave quite precisely.
It is convenient to use as parameter the ratio
\[
 p=\frac{\min_{\partial D}|x|}{\max_{\partial D}|x|}.
\]
We shall follow the waves from the disk in the direction of decreasing $p$.

We regard a drop as a pair consisting of its speed and its positively
oriented boundary, with the $C^2$ topology on regular parametrisations,
modulo rotations and orientation-preserving reparametrisations. By the
branch from a disk we mean the connected component of the non-circular
embedded solutions of area $\pi R^2$ containing the local waves from
that disk.

\begin{theorem}\label{prop:rigid-contact}
Let $n\ge2$ be an integer. On the branch of rigidly rotating drops of
positive speed bifurcating at $c=\sqrt{S(n^2-1)}$, the radius ratio $p$
is a global parameter ranging over $(p_c,1)$, where $0\le p_c<1$.
The interfaces are simple analytic curves with $n$-fold rotational symmetry
and a reflection symmetry. As $p\downarrow p_c$, the speed tends to a finite
positive limit and the interfaces, suitably parametrised, converge in
$C^\infty$ to a regular immersed curve. Its only multiple points are
double points of quadratic tangency. More precisely,
\begin{enumerate}
\item[(i)] if $n=2$, then $p_c=0$ and there is just one such point,
at the origin,
\item[(ii)] if $n\ge3$, then $0<p_c<\cos(\pi/n)$ and there are exactly
$n$ such points, one on each ray through a point of maximum radius.
\end{enumerate}
In both cases the drops cease to be star-shaped with respect to the
origin before self-contact occurs. The branch with negative speed is
obtained by changing the signs of $a$ and $c$.
\end{theorem}

\subsection{The angle between consecutive extrema of the radius}

Let $x$ be a positively oriented arclength parametrisation of the
interface, $\nu$ its outer unit normal and $T=J\nu$ its unit tangent.
Since $\nu'=\kappa T$, the equation for the curvature and its first
integral are
\begin{equation}\label{eq:rigid-first}
 \kappa=\frac{B}{\sigma}+\frac{c^2}{2\sigma}|x|^2,\qquad
 x\cdot\nu=C+\frac{B}{2\sigma}|x|^2+\frac{c^2}{8\sigma}|x|^4.
\end{equation}
Write $A=\max|x|$ and $y=|x|/A$. We first construct an arc along which
$y$ increases from $p$ to $1$, with the tangent pointing in the
direction of increasing polar angle at both ends. Substituting
$x\cdot\nu=|x|$ at these ends into \eqref{eq:rigid-first}, we obtain
\begin{equation}\label{eq:rigid-contact-support}
 \begin{aligned}
 \frac{x\cdot\nu}{|x|}=H_{b,p}(y)&=H_{0,p}(y)-b\,g_p(y),&
 b&=\frac{c^2 A^3}{8\sigma},\\
 H_{0,p}(y)&=\frac{y^2+p}{(1+p)y},&
 g_p(y)&=\frac{(1-y^2)(y^2-p^2)}{y}.
 \end{aligned}
\end{equation}
In particular $BA/(2\sigma)=(1+p)^{-1}-b(1+p^2)$.
The radial and angular components of $T$ are respectively
$\sqrt{1-H_{b,p}^2}$ and $H_{b,p}$. Thus, on writing
$F(u)=u/\sqrt{1-u^2}$, the angle swept out by the arc is
\begin{equation}\label{eq:rigid-angle}
 \Theta(b,p)=\int_p^1 F(H_{b,p}(y))\,\frac{\dd y}{y}.
\end{equation}
Observe that the polar angle need not be monotone on this arc.

\begin{lemma}\label{lem:rigid-angle}
For each $0<p<1$ there is a unique $b=b(p)>0$ for which
$|H_{b,p}(y)|<1$ on $p<y<1$ and $\Theta(b,p)=\pi/n$.
The function $b(p)$ is real analytic and extends real analytically
to $p=1$, with $b(1)=(n^2-1)/8$.
\end{lemma}

\begin{proof}
For $b\ge0$ the required strict inequalities hold precisely when
\[
 b<b_-(p):=\min_{p<y<1}\frac{1+H_{0,p}(y)}{g_p(y)}
          =\frac{4}{(1+p)(1-p)^2}.
\]
Indeed, we have the two factorisations
\begin{equation}\label{eq:rigid-contact-factor}
 \begin{aligned}
 1-H_{b,p}(y)&=\frac{(1-y)(y-p)}{y}
 \big[(1+p)^{-1}+b(1+y)(y+p)\big],\\
 1+H_{b,p}(y)&=\frac{(1+y)(y+p)}{y}
 \big[(1+p)^{-1}-b(1-y)(y-p)\big].
 \end{aligned}
\end{equation}
The maximum of $(1-y)(y-p)$ occurs at $y_0=(1+p)/2$.
For $b=0$ the arc is half of a circle of radius $(1+p)A/2$ whose
centre is at distance $(1-p)A/2$ from the origin. Hence
$\Theta(0,p)=\pi$. As $b$ increases, $\Theta$ decreases strictly.
At $y_0$ the function
$1+H_{b_-(p),p}$ and its derivative both vanish. Consequently, near
$y_0$,
\[
 1+H_{b,p}(y)\le C\big(b_-(p)-b+(y-y_0)^2\big).
\]
The integral over a small neighbourhood of $y_0$ tends to $-\infty$
as $b\uparrow b_-(p)$, whereas the positive part of the integrand is
bounded by the integrable function corresponding to $b=0$.

To see the dependence on the parameters, set
$y=p+(1-p)\sin^2 t$, $0\le t\le\pi/2$. By
\eqref{eq:rigid-contact-factor} the integrand in \eqref{eq:rigid-angle},
including the change of variable, becomes
\begin{equation}\label{eq:rigid-regular}
 \frac{2H_{b,p}(y)}
 {\sqrt{y(1+H_{b,p}(y))\big[(1+p)^{-1}+b(1+y)(y+p)\big]}}.
\end{equation}
This expression is analytic up to both ends of the interval. Thus
$\Theta$ is analytic, and differentiation in \eqref{eq:rigid-angle}
gives $\Theta_b<0$ since $F'>0$ and $g_p>0$ in the interior. This proves
existence, uniqueness and analyticity for $0<p<1$. At $p=1$,
\eqref{eq:rigid-regular} reduces to $2/\sqrt{1+8b}$, so that
$\Theta(b,1)=\pi/\sqrt{1+8b}$. The implicit function theorem at
$((n^2-1)/8,1)$ gives the asserted extension.
\end{proof}

In what follows let $H_p=H_{b(p),p}$, $\delta=\pi/n$ and
\[
 \theta_p(y)=\int_p^y F(H_p(z))\,\frac{\dd z}{z}.
\]
Starting with the arc $Ay(\cos\theta_p(y),\sin\theta_p(y))$, we reflect
in the ray of angle $\delta$ and rotate the resulting pair of arcs by
multiples of $2\delta$. This gives a closed analytic immersion. Indeed,
in the variable $t$ above, $y$ is even about each endpoint, and
\eqref{eq:rigid-regular} is even and strictly positive there. In the
interior $\dd y/\dd t>0$. Differentiation of the second equation of
\eqref{eq:rigid-first} now gives the first, since $x\cdot T>0$ on the
open increasing arc. The curvature equation holds everywhere by
reflection and continuity.

The curve is simple precisely when
\begin{equation}\label{eq:rigid-contact-wedge}
 0<\theta_p(y)<\delta\qquad (p<y<1).
\end{equation}
In fact, under this condition the open arcs lie in disjoint sectors,
and each is simple since its radius is strictly monotone. If the
condition fails, an interior point of an arc lies on one of its two
bounding rays and coincides with its reflection. For a simple curve
the area enclosed when $A=1$ is
\begin{equation}\label{eq:rigid-area}
 \mathcal A(p)=n\int_p^1 y F(H_p(y))\,\dd y,\qquad
 \pi p^2\le\mathcal A(p)\le\pi.
\end{equation}
Here we have used the signed area formula and the fact that the
curve winds once about the origin. We therefore take
$A=R\sqrt{\pi/\mathcal A(p)}$ and $c=\sqrt{8\sigma b(p)/A^3}$.

For $p$ close to $1$ we have $H_p>0$, so \eqref{eq:rigid-contact-wedge}
holds and the curve is a radial graph. In particular $A\to R$ and
$c^2\to S(n^2-1)$. To identify the branch, put $\varepsilon=1-p$.
In the variable $t$ we have $y=1-\varepsilon\cos^2 t$ and
$\theta_p(y(t))=2t/n+O(\varepsilon)$ by \eqref{eq:rigid-regular}.
Since the total angle is $\delta$, integration of $n y^2\,\dd\theta_p$
gives $\mathcal A(p)=\pi(1-\varepsilon)+O(\varepsilon^2)$. Hence the
radius as a function of polar angle satisfies
\[
 \rho_p(\theta)=R-\tfrac12 R\varepsilon\cos(n\theta)
                  +O(\varepsilon^2)
 \qquad\text{in } C^{2,\alpha}.
\]
The expansion in this norm follows by analytic inversion of the angle
in $t$ near $p=1$ and reflection. On setting $a=c$ in \eqref{eq:aff},
the eigenvalue is $R[S(n^2-1)-c^2]$ for mode $n$. At its positive
zero the kernel in the even $n$-fold class is one dimensional and the
derivative in $c$ along $a=c$ is $-2Rc\ne0$. Local uniqueness in the
simple eigenvalue theorem \cite{CR}, applied to \eqref{eq:global2-compact}
with $a=c$, identifies these curves with one half of the bifurcating
branch. Rotation through $\pi/n$ gives the other half.
\subsection{Parametrisation of the entire branch}

We show that the foregoing construction accounts for the whole component
in theorem~\ref{prop:rigid-contact}. No symmetry assumption on a member
of this component will be needed. For an arclength parametrisation $x(s)$
put $w=|x|^2$ and write
\[
 G(w)=C+\frac{B}{2\sigma}w+\frac{c^2}{8\sigma}w^2 .
\]
Since $T'=-\kappa\nu$, \eqref{eq:rigid-first} gives
\begin{equation}\label{eq:rigid-autonomous}
 w'=2x\cdot T,\qquad
 w''=2-2\left(\frac B\sigma+\frac{c^2}{2\sigma}w\right)G(w).
\end{equation}
If $w'=w''=0$ at a point, uniqueness for this autonomous equation makes
$w$ constant, contrary to the exclusion of circles. All the critical
points of $w$ are therefore non-degenerate. Their number is locally
constant in the $C^2$ topology and hence constant on the component.
By the expansion of $(\rho_p-R)/(1-p)$ above, there are $n$ minima
and $n$ maxima near the disk, and consequently on the entire branch.

Reflection in any critical time preserves the Cauchy data in
\eqref{eq:rigid-autonomous}. Thus successive monotone arcs of $w$ have
equal length and are reflections of one another. In particular the
minimum values all agree, as do the maximum values. If the curve passed
through the origin, it would pass through it at least $n$ times, contrary
to embeddedness. The winding number about the origin is therefore defined
throughout the component and is equal to one, its value near the disk.

Let $\theta$ be a continuous lift of the polar angle. Since
$\theta'=x\cdot\nu/w=G(w)/w$, the signed increments of $\theta$ on the
$2n$ arcs are equal. Their sum is $2\pi$, so each is $\pi/n$, even if
$\theta'$ changes sign. At a minimum and a maximum the inner and outer
concentric tangent circles give $x\cdot\nu=|x|$. On an open increasing
arc $x\cdot T>0$, whence $|H_{b,p}|<1$ there. It follows from
lemma~\ref{lem:rigid-angle} that $b=b(p)$. The area formula
\eqref{eq:rigid-area} determines $A$, and positivity determines $c$.
After rotating a minimum onto the positive horizontal axis, integration
of $\theta'$ now recovers exactly the curve constructed above.

Let $I_n$ be the component adjacent to $1$ of the set of $p\in(0,1)$
satisfying \eqref{eq:rigid-contact-wedge}. This set is open by
\eqref{eq:rigid-regular} at the endpoints and compactness in the interior.
The ratio $p$ is continuous on the branch, so its image is contained
in $I_n$. Conversely, \eqref{eq:rigid-regular} and \eqref{eq:rigid-area}
give a continuous family of regular embedded curves and speeds on $I_n$,
in the topology specified above. This family contains the local waves
and hence lies in the same component. We have proved that $p$ is
one-to-one and onto $I_n$, with continuous inverse. Write $I_n=(p_c,1)$.

\subsection{The first point of contact}

Two elementary comparisons will enable us to distinguish the two-lobed
waves from the waves of higher symmetry.

\begin{lemma}\label{lem:rigid-comparison}
For $p<y<1$ one has
\begin{equation}\label{eq:rigid-reciprocal}
 \theta_p(y)+\theta_p(p/y)>\delta .
\end{equation}
If $\theta_p$ has an interior local maximum at $y_-$, then it is the
only such maximum, $\theta_p''(y_-)<0$, and
\begin{equation}\label{eq:rigid-upper}
 \theta_p(y_-)<\arccos(p/y_-)<\pi/2 .
\end{equation}
\end{lemma}

\begin{proof}
The first comparison follows from
$H_{0,p}(p/y)=H_{0,p}(y)$ and $g_p(p/y)=(p/y^2)g_p(y)$.
For $p<y<\sqrt p$ these identities give $H_p(y)>H_p(p/y)$.
Integrating with measure $\dd y/y$ from $p$ to any point of
$(p,\sqrt p]$ proves \eqref{eq:rigid-reciprocal} on this interval.
The substitution $y\mapsto p/y$ gives the remaining half.

For the second comparison, observe that $yH_p(y)$ is a quadratic
polynomial in $y^2$ with positive leading coefficient and positive
values at both endpoints. Thus an interior maximum of the angle
requires two simple zeros of $H_p$, the smaller of which is $y_-$.
In particular $\theta_p''(y_-)=H_p'(y_-)/y_-<0$. Now
\begin{equation}\label{eq:rigid-inner}
 H_p(y)-\frac p y
  =\frac{y^2-p^2}{y}\left[\frac{1}{1+p}-b(p)(1-y^2)\right].
\end{equation}
The expression in brackets is increasing and is negative at $y_-$.
Thus $H_p(y)<p/y$ for $p<y\le y_-$, and integration gives
\eqref{eq:rigid-upper}.
\end{proof}

\begin{proof}[\normalfont\bfseries Proof of theorem~\ref{prop:rigid-contact} for $n\ge3$]
We first show that $p_c>0$. The quantity $b(p)$ remains bounded as $p\downarrow0$,
as can be seen by evaluating $H_p(1/2)>-1$. For fixed $M>1$,
\eqref{eq:rigid-inner} gives $H_p(pz)\to 1/z$ for $1<z\le M$.
By \eqref{eq:rigid-contact-factor} the integrand after this substitution
is bounded by $C_M(z-1)^{-1/2}$. It follows that
\[
 \lim_{p\downarrow0}\theta_p(pM)=
 \int_1^M F(1/z)\,\frac{\dd z}{z}=\arccos(1/M).
\]
Choosing $M$ so that the last quantity exceeds $\pi/n$ proves the claim.

At $p=p_c$ the angle lies in $[0,\delta]$ and attains one endpoint
value in the interior. By \eqref{eq:rigid-reciprocal} that value must
be $\delta$. By lemma~\ref{lem:rigid-comparison} it is attained at
just one interior radius $y_-$, and $p_c<y_-\cos\delta<\cos\delta$.
In the local coordinates $(y,\theta)$ the two arcs have angles
$\theta_{p_c}(y)$ and $2\delta-\theta_{p_c}(y)$. Their difference
vanishes to exactly second order at $y_-$. The change to Cartesian
coordinates is regular there. Rotating this pair of arcs gives exactly
$n$ quadratic tangencies, and the strict inequalities elsewhere exclude
any further intersections.

By \eqref{eq:rigid-area}, $\mathcal A(p)$ has a positive limit at $p_c$,
since the integral is continuous in the variable $t$ and
$\mathcal A(p)\ge\pi p_c^2$. Thus $A$ and $c$ have finite positive
limits. Formula \eqref{eq:rigid-regular} gives smooth convergence of
the parametrised curves. Finally $H_{p_c}$ is negative between its two
simple zeros. The same is true for $p>p_c$ sufficiently close to $p_c$,
so $x\cdot\nu<0$ on part of each of these interfaces. This precludes
star-shapedness with respect to the origin.
\end{proof}

\subsection{The two-lobed wave}

When $n=2$, the estimate \eqref{eq:rigid-upper} prevents contact at
any positive radius ratio. In passing to $p=0$ we must take account of
the angle swept out near the minimum radius. Although this part of the
arc shrinks to a point, its contribution to the angle tends to $\pi/2$.

\begin{proof}[\normalfont\bfseries Proof of theorem~\ref{prop:rigid-contact} for $n=2$]
Since $\delta=\pi/2$, \eqref{eq:rigid-upper} gives $\theta_p(y)<\delta$
in the interior, and \eqref{eq:rigid-reciprocal} gives $\theta_p(y)>0$.
Thus \eqref{eq:rigid-contact-wedge} holds for every $0<p<1$.

We first determine the limiting value of $b(p)$. Put
\[
 h_b(y)=(1-b)y+by^3,\qquad
 I(b)=\int_0^1 F(h_b(y))\,\frac{\dd y}{y}.
\]
For $1\le b<4$ we have $-1<h_b(y)<1$ on $0<y<1$, since
$h_4(y)=4y^3-3y$ has minimum $-1$ at $y=1/2$. We claim that
\begin{equation}\label{eq:rigid-limit-angle}
 \lim_{p\downarrow0}\Theta(b,p)=\frac{\pi}{2}+I(b)
\end{equation}
locally uniformly for $1\le b<4$. To see this, fix a compact interval
of such $b$ and let $0<p<y<\eta$ with $\eta$ small. From
\eqref{eq:rigid-inner}, with $b$ in place of $b(p)$, and
\eqref{eq:rigid-contact-factor} we have
\[
 |H_{b,p}(y)-p/y|\le C y(1-p/y),\qquad
 1-H_{b,p}(y)\ge C^{-1}(1-p/y),\qquad H_{b,p}(y)\ge-1/2.
\]
On $[\eta,1]$ the functions $H_{b,p}$ converge uniformly to $h_b$,
so $1+H_{b,p}$ is bounded away from zero there as well. In particular
the angles are defined for all sufficiently small $p$. Using
$F'(u)=(1-u^2)^{-3/2}$ gives
\[
 \int_p^\eta\big|F(H_{b,p}(y))-F(p/y)\big|\,\frac{\dd y}{y}
 \le C\int_p^\eta (1-p/y)^{-1/2}\,\dd y\le C'\eta .
\]
The integral of $F(p/y)/y$ over $(p,\eta)$ is $\arccos(p/\eta)$.
On $[\eta,1]$ the integrand in \eqref{eq:rigid-angle} is bounded by
$C_\eta(1-y)^{-1/2}$. Letting $p\downarrow0$ and then $\eta\downarrow0$
proves \eqref{eq:rigid-limit-angle}.

The function $I$ is continuous and strictly decreasing, with $I(1)>0$.
As $b\uparrow4$ the quadratic minimum of $h_4$ at $1/2$ gives
$I(b)\to-\infty$ by the same estimate as in lemma~\ref{lem:rigid-angle}.
Hence $I$ has a unique zero $b_*\in(1,4)$. Applying
\eqref{eq:rigid-limit-angle} on either side of $b_*$ and using
monotonicity of $\Theta$ in $b$ gives $b(p)\to b_*$.

Write $h_*=h_{b_*}$ and $y_0=\sqrt{1-1/b_*}$. The limiting area is
strictly positive. Indeed, by \eqref{eq:rigid-area} and $I(b_*)=0$,
\[
 \lim_{p\downarrow0}\mathcal A(p)=
 2\int_0^1 (y^2-y_0^2) F(h_*(y))\,\frac{\dd y}{y}>0,
\]
as both factors change sign at $y_0$ from negative to positive.
The length of the increasing arc divided by $A$ tends to
$\int_0^1(1-h_*^2)^{-1/2}\dd y$. For both limits, the contribution
from $(p,\eta)$ is bounded by $C\int_p^\eta(1-p/y)^{-1/2}\dd y$
by the estimates above. It follows that $A$, $c$ and the length
of the arc have finite positive limits, and $B$ also has a finite limit.
The arclength equations
\[
 x'=T,\qquad T'=\left(\frac B\sigma+\frac{c^2}{2\sigma}|x|^2\right)JT,
 \qquad x(0)=(pA,0),\quad T(0)=(0,1)
\]
now give $C^\infty$ convergence after rescaling arclength to a fixed
interval. In particular the immersion stays regular through the origin.

For $0<y<1$ the limiting angle is
\[
 \theta_*(y)=\frac{\pi}{2}-\int_y^1 F(h_*(z))\,\frac{\dd z}{z}.
\]
It decreases from $\pi/2$ to its minimum at $y_0$ and increases back
to $\pi/2$. Since $h_*(z)<z$ for $0<z<1$, the integral from $y_0$
to $1$ is less than $\int_{y_0}^1(1-z^2)^{-1/2}\dd z<\pi/2$.
All four open arcs therefore lie in distinct open quadrants. Only
the two points of minimum radius coincide in the limit. Their tangents
are opposite and the curvature at either point is
$2(1-b_*)/\lim_{p\downarrow0} A\ne0$. Rotation through $\pi$ maps one
arc to the other, so their curvature vectors are opposite and the
contact is quadratic. Finally, $h_*<0$ on $(0,y_0)$, which gives
$H_p<0$ somewhere for all sufficiently small $p>0$.
\end{proof}

There is also a simple description of the first radial tangencies.
Let $(p_s,1)$ be the component adjacent to $1$ of the set of $p$
for which $H_p$ is everywhere positive. The two proofs above give
$p_c<p_s<1$. At $p_s$ the quadratic polynomial $yH_{p_s}(y)$ in $y^2$
has a double zero in the interior. Consequently the polar angle on
each of the $2n$ arcs has a stationary point of order three, that is,
its first two derivatives vanish and its third derivative does not.
The interface is still simple at $p_s$. These conclusions concern the
physical interface along $a=c$. They do not determine the behaviour
of the conformal factor along a branch with $a$ fixed.

\subsection{The limiting profiles}

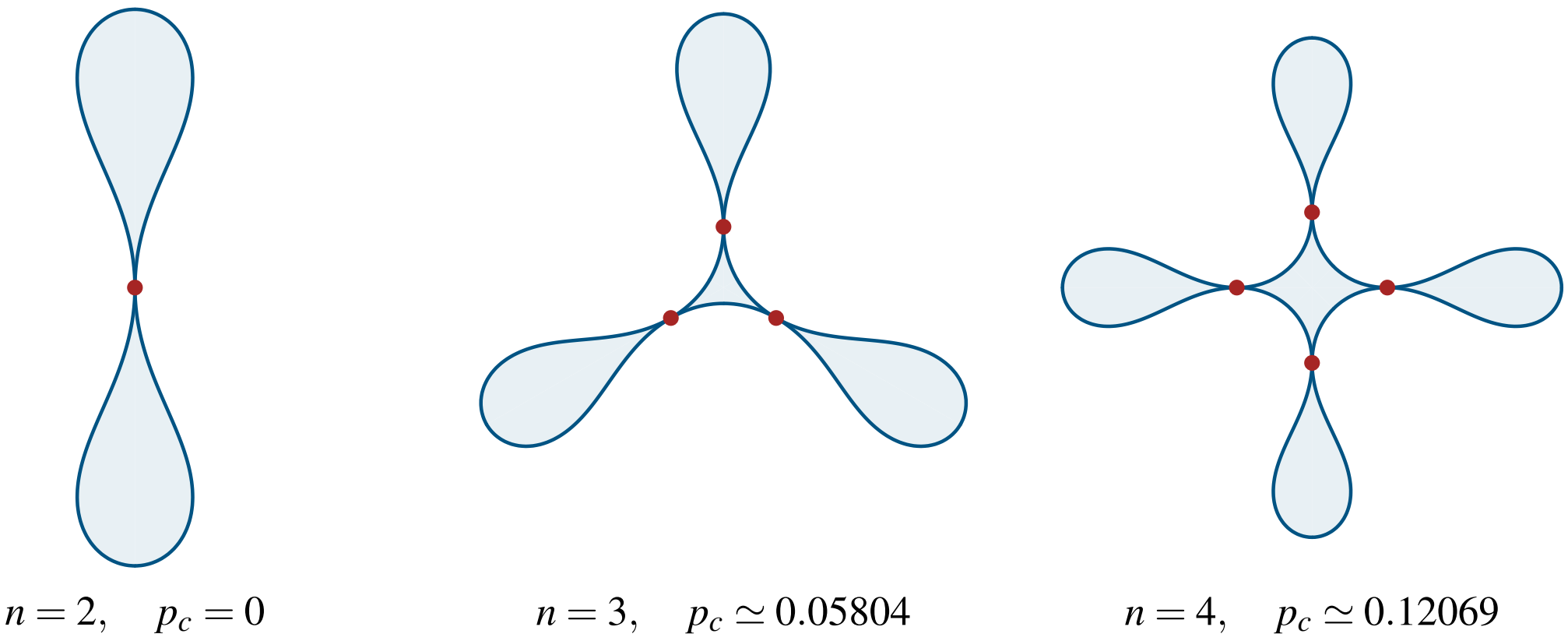
\begin{figure}[htbp]
\centering
\begin{tikzpicture}[font=\small,line cap=round,line join=round]
  % One increasing arc in units of A, reflected and rotated about the origin.
  \def\drawlobes#1{%
    \foreach \turn in {#1}{
      \begin{scope}[rotate=\turn]
        \foreach \sgn in {1,-1}{
          \begin{scope}[yscale=\sgn]
            \fill[linkblue!9] (0,0) -- \dropArc -- cycle;
            \draw[linkblue,line width=.85pt] \dropArc;
          \end{scope}
        }
      \end{scope}
    }
  }
  \tikzset{touch/.style={circle,fill=headingred,inner sep=0pt,minimum size=3.8pt}}
  % n = 2, b = 1.684772879317, A/R = 2.631078702890
  \begin{scope}[xshift=0.00cm]
    \begin{scope}[rotate=0,scale=2.36270868]
      \def\dropArc{(0,0)
        .. controls (0,0.0095579) and (0.0001878,0.0191158) .. (0.0005626,0.0286663)
        .. controls (0.0009373,0.0382169) and (0.0014989,0.04776) .. (0.0022448,0.0572888)
        .. controls (0.0029907,0.0668175) and (0.0039208,0.0763318) .. (0.0050306,0.0858251)
        .. controls (0.0061404,0.0953183) and (0.0074301,0.1047905) .. (0.0088933,0.1142357)
        .. controls (0.0103565,0.1236809) and (0.0119933,0.1330992) .. (0.013796,0.1424855)
        .. controls (0.0155987,0.1518719) and (0.0175672,0.1612263) .. (0.0196922,0.170545)
        .. controls (0.0218173,0.1798636) and (0.0240989,0.1891465) .. (0.0265264,0.198391)
        .. controls (0.0289539,0.2076355) and (0.0315272,0.2168416) .. (0.0342343,0.2260081)
        .. controls (0.0369414,0.2351746) and (0.0397823,0.2443015) .. (0.0427438,0.253389)
        .. controls (0.0457053,0.2624765) and (0.0487873,0.2715247) .. (0.0519755,0.2805352)
        .. controls (0.0551636,0.2895457) and (0.058458,0.2985185) .. (0.0618429,0.3074569)
        .. controls (0.0652279,0.3163953) and (0.0687035,0.3252993) .. (0.0722533,0.3341736)
        .. controls (0.075803,0.3430479) and (0.0794268,0.3518924) .. (0.0831072,0.3607133)
        .. controls (0.0867875,0.3695342) and (0.0905244,0.3783315) .. (0.0942991,0.3871124)
        .. controls (0.0980738,0.3958934) and (0.1018863,0.404658) .. (0.1057168,0.4134147)
        .. controls (0.1095473,0.4221715) and (0.1133959,0.4309203) .. (0.1172412,0.4396705)
        .. controls (0.1210866,0.4484208) and (0.1249289,0.4571724) .. (0.1287455,0.4659352)
        .. controls (0.1325621,0.474698) and (0.1363531,0.483472) .. (0.1400943,0.4922673)
        .. controls (0.1438355,0.5010625) and (0.1475269,0.5098791) .. (0.1511427,0.5187266)
        .. controls (0.1547585,0.5275742) and (0.1582987,0.5364528) .. (0.1617353,0.5453715)
        .. controls (0.1651719,0.5542902) and (0.1685049,0.563249) .. (0.1717044,0.5722555)
        .. controls (0.1749039,0.5812619) and (0.1779698,0.5903162) .. (0.1808698,0.5994235)
        .. controls (0.1837697,0.6085308) and (0.1865038,0.6176913) .. (0.1890372,0.6269074)
        .. controls (0.1915706,0.6361234) and (0.1939034,0.645395) .. (0.1959986,0.6547204)
        .. controls (0.1980938,0.6640458) and (0.1999514,0.6734251) .. (0.2015326,0.6828513)
        .. controls (0.2031139,0.6922775) and (0.2044186,0.7017507) .. (0.2054066,0.7112573)
        .. controls (0.2063947,0.720764) and (0.207066,0.7303043) .. (0.2073799,0.7398571)
        .. controls (0.2076938,0.7494098) and (0.2076502,0.758975) .. (0.2072095,0.7685228)
        .. controls (0.2067688,0.7780705) and (0.2059308,0.7876008) .. (0.2046587,0.7970736)
        .. controls (0.2033866,0.8065465) and (0.2016801,0.8159619) .. (0.1995076,0.8252696)
        .. controls (0.197335,0.8345773) and (0.1946962,0.8437773) .. (0.1915673,0.8528085)
        .. controls (0.1884384,0.8618397) and (0.1848191,0.8707022) .. (0.1806967,0.8793253)
        .. controls (0.1765743,0.8879485) and (0.1719485,0.8963322) .. (0.1668207,0.9043981)
        .. controls (0.1616928,0.912464) and (0.1560628,0.9202118) .. (0.1499488,0.9275584)
        .. controls (0.1438347,0.934905) and (0.1372367,0.94185) .. (0.130192,0.9483095)
        .. controls (0.1231473,0.954769) and (0.1156559,0.9607427) .. (0.1077753,0.9661509)
        .. controls (0.0998946,0.9715591) and (0.0916248,0.9764015) .. (0.0830424,0.9806082)
        .. controls (0.0744601,0.9848149) and (0.0655654,0.9883856) .. (0.0564518,0.9912657)
        .. controls (0.0473381,0.9941458) and (0.0380059,0.996335) .. (0.0285607,0.9977986)
        .. controls (0.0191156,0.9992622) and (0.0095579,1) .. (0,1)
      }
      \drawlobes{0,180}
      \node[touch] at (0,0) {};
    \end{scope}
    \node at (0,-2.78) {$n=2,\quad p_c=0$};
  \end{scope}
  % n = 3, b = 2.321408238854, A/R = 2.588032119992
  \begin{scope}[xshift=5.00cm]
    \begin{scope}[rotate=30,scale=2.32405284]
      \def\dropArc{(0.0580355,0)
        .. controls (0.0580355,0.0084136) and (0.0583263,0.0168272) .. (0.0589066,0.0252207)
        .. controls (0.0594869,0.0336143) and (0.0603566,0.0419878) .. (0.0615115,0.0503217)
        .. controls (0.0626664,0.0586557) and (0.0641065,0.0669501) .. (0.0658249,0.0751863)
        .. controls (0.0675433,0.0834225) and (0.06954,0.0916006) .. (0.0718056,0.0997034)
        .. controls (0.0740713,0.1078062) and (0.0766058,0.1158337) .. (0.0793977,0.1237706)
        .. controls (0.0821896,0.1317075) and (0.0852388,0.1395537) .. (0.0885318,0.1472961)
        .. controls (0.0918249,0.1550385) and (0.0953617,0.162677) .. (0.0991273,0.1702009)
        .. controls (0.1028929,0.1777248) and (0.1068872,0.185134) .. (0.111094,0.1924204)
        .. controls (0.1155068,0.2000636) and (0.1201533,0.2075716) .. (0.125014,0.2149381)
        .. controls (0.1298746,0.2223046) and (0.1349492,0.2295297) .. (0.1402175,0.2366104)
        .. controls (0.1454857,0.2436911) and (0.1509477,0.2506275) .. (0.1565827,0.25742)
        .. controls (0.1622177,0.2642124) and (0.1680258,0.270861) .. (0.1739867,0.2773694)
        .. controls (0.1799475,0.2838779) and (0.186061,0.2902462) .. (0.1923073,0.2964812)
        .. controls (0.1985536,0.3027162) and (0.2049325,0.308818) .. (0.2114249,0.3147964)
        .. controls (0.2179172,0.3207747) and (0.2245229,0.3266297) .. (0.2312232,0.332374)
        .. controls (0.2379236,0.3381183) and (0.2447186,0.3437518) .. (0.2515904,0.3492898)
        .. controls (0.2584622,0.3548279) and (0.2654107,0.3602704) .. (0.2724187,0.3656351)
        .. controls (0.2794266,0.3709997) and (0.2864941,0.3762865) .. (0.2936041,0.3815151)
        .. controls (0.3007142,0.3867437) and (0.3078669,0.3919142) .. (0.3150456,0.3970481)
        .. controls (0.3222243,0.4021821) and (0.3294291,0.4072795) .. (0.336643,0.4123638)
        .. controls (0.343857,0.417448) and (0.3510803,0.4225191) .. (0.3582955,0.4276017)
        .. controls (0.3655106,0.4326843) and (0.3727177,0.4377785) .. (0.3798982,0.4429099)
        .. controls (0.3870786,0.4480414) and (0.3942325,0.4532103) .. (0.4013396,0.458443)
        .. controls (0.4084466,0.4636757) and (0.4155069,0.4689723) .. (0.4224975,0.4743594)
        .. controls (0.4294882,0.4797466) and (0.4364094,0.4852245) .. (0.4432351,0.4908192)
        .. controls (0.4500608,0.4964139) and (0.456791,0.5021257) .. (0.463396,0.5079794)
        .. controls (0.470001,0.5138331) and (0.4764807,0.5198288) .. (0.4828005,0.5259892)
        .. controls (0.4891203,0.5321497) and (0.4952803,0.5384749) .. (0.5012407,0.5449838)
        .. controls (0.507201,0.5514927) and (0.5129617,0.5581854) .. (0.5184772,0.5650753)
        .. controls (0.5239927,0.5719651) and (0.529263,0.5790523) .. (0.5342371,0.5863427)
        .. controls (0.5392111,0.5936331) and (0.5438889,0.6011269) .. (0.5482141,0.60882)
        .. controls (0.5525394,0.616513) and (0.5565121,0.6244056) .. (0.5600724,0.6324812)
        .. controls (0.5636327,0.6405568) and (0.5667805,0.6488156) .. (0.5694545,0.6572264)
        .. controls (0.5721286,0.6656371) and (0.5743287,0.6741999) .. (0.5759958,0.6828666)
        .. controls (0.5776629,0.6915334) and (0.5787966,0.700304) .. (0.5793444,0.7091126)
        .. controls (0.5798922,0.7179212) and (0.5798537,0.7267676) .. (0.5791882,0.7355681)
        .. controls (0.5785227,0.7443686) and (0.5772298,0.7531229) .. (0.5752864,0.7617319)
        .. controls (0.573343,0.7703408) and (0.5707487,0.7788041) .. (0.5675033,0.7870113)
        .. controls (0.5642578,0.7952185) and (0.5603609,0.8031692) .. (0.5558392,0.8107484)
        .. controls (0.5513175,0.8183277) and (0.5461709,0.825535) .. (0.5404544,0.832259)
        .. controls (0.5347378,0.8389831) and (0.5284516,0.8452233) .. (0.5216779,0.8508808)
        .. controls (0.5149041,0.8565383) and (0.5076432,0.8616126) .. (0.5,0.8660254)
      }
      \drawlobes{0,120,240}
      \node[touch] at (60:0.22218793) {};
      \node[touch] at (180:0.22218793) {};
      \node[touch] at (300:0.22218793) {};
    \end{scope}
    \node at (0,-2.78) {$n=3,\quad p_c\simeq 0.05804$};
  \end{scope}
  % n = 4, b = 2.718955220774, A/R = 2.360872147379
  \begin{scope}[xshift=10.00cm]
    \begin{scope}[rotate=-45,scale=2.12006319]
      \def\dropArc{(0.1206878,0)
        .. controls (0.1206878,0.0099466) and (0.121219,0.0198932) .. (0.1222765,0.0297834)
        .. controls (0.1233339,0.0396737) and (0.1249175,0.0495075) .. (0.1270124,0.059231)
        .. controls (0.1291072,0.0689545) and (0.1317133,0.0785676) .. (0.1348068,0.0880209)
        .. controls (0.1379002,0.0974743) and (0.1414809,0.1067678) .. (0.1455174,0.1158586)
        .. controls (0.1495539,0.1249493) and (0.1540461,0.1338373) .. (0.1589564,0.1424874)
        .. controls (0.1638667,0.1511374) and (0.169195,0.1595496) .. (0.1748998,0.1676977)
        .. controls (0.1806045,0.1758458) and (0.1866855,0.1837298) .. (0.1930988,0.1913327)
        .. controls (0.1995121,0.1989357) and (0.2062576,0.2062576) .. (0.2132909,0.2132909)
        .. controls (0.2189089,0.2189089) and (0.2247106,0.224343) .. (0.2306736,0.2295934)
        .. controls (0.2366366,0.2348438) and (0.242761,0.2399105) .. (0.2490255,0.2447973)
        .. controls (0.25529,0.2496841) and (0.2616945,0.254391) .. (0.2682188,0.258925)
        .. controls (0.2747432,0.2634589) and (0.2813875,0.2678199) .. (0.2881329,0.272018)
        .. controls (0.2948784,0.276216) and (0.301725,0.280251) .. (0.3086557,0.2841356)
        .. controls (0.3155863,0.2880202) and (0.322601,0.2917545) .. (0.3296843,0.2953533)
        .. controls (0.3367675,0.2989522) and (0.3439194,0.3024157) .. (0.3511259,0.3057609)
        .. controls (0.3583324,0.3091062) and (0.3655936,0.3123332) .. (0.3728971,0.315461)
        .. controls (0.3802006,0.3185888) and (0.3875464,0.3216174) .. (0.3949234,0.3245676)
        .. controls (0.4023004,0.3275178) and (0.4097087,0.3303896) .. (0.4171381,0.3332053)
        .. controls (0.4245676,0.336021) and (0.4320182,0.3387805) .. (0.4394806,0.3415076)
        .. controls (0.4469429,0.3442347) and (0.4544171,0.3469294) .. (0.461894,0.3496166)
        .. controls (0.4693708,0.3523038) and (0.4768504,0.3549835) .. (0.4843232,0.3576819)
        .. controls (0.491796,0.3603802) and (0.4992622,0.3630972) .. (0.5067115,0.3658599)
        .. controls (0.5141608,0.3686226) and (0.5215932,0.371431) .. (0.5289972,0.374313)
        .. controls (0.5364011,0.3771951) and (0.5437766,0.3801507) .. (0.5511097,0.3832084)
        .. controls (0.5584429,0.3862661) and (0.5657337,0.3894258) .. (0.5729655,0.3927162)
        .. controls (0.5801972,0.3960065) and (0.5873698,0.3994275) .. (0.5944628,0.4030073)
        .. controls (0.6015557,0.406587) and (0.608569,0.4103256) .. (0.6154772,0.4142499)
        .. controls (0.6223855,0.4181742) and (0.6291889,0.4222842) .. (0.6358566,0.4266047)
        .. controls (0.6425243,0.4309251) and (0.6490564,0.435456) .. (0.655416,0.4402182)
        .. controls (0.6617757,0.4449804) and (0.667963,0.4499741) .. (0.6739347,0.4552147)
        .. controls (0.6799063,0.4604553) and (0.6856624,0.4659428) .. (0.6911532,0.4716852)
        .. controls (0.6966441,0.4774276) and (0.7018696,0.483425) .. (0.7067747,0.4896751)
        .. controls (0.7116798,0.4959253) and (0.7162642,0.5024284) .. (0.7204687,0.5091698)
        .. controls (0.7246732,0.5159113) and (0.7284975,0.5228911) .. (0.7318806,0.5300799)
        .. controls (0.7352637,0.5372687) and (0.7382054,0.5446665) .. (0.7406466,0.5522273)
        .. controls (0.7430878,0.559788) and (0.7450282,0.5675117) .. (0.7464153,0.5753348)
        .. controls (0.7478023,0.5831578) and (0.7486356,0.5910802) .. (0.7488743,0.5990217)
        .. controls (0.749113,0.6069632) and (0.7487568,0.6149236) .. (0.7477817,0.6228086)
        .. controls (0.7468067,0.6306936) and (0.7452125,0.6385029) .. (0.742997,0.6461328)
        .. controls (0.7407814,0.6537628) and (0.7379444,0.6612128) .. (0.7345081,0.6683764)
        .. controls (0.7310718,0.6755399) and (0.7270364,0.6824164) .. (0.7224496,0.6889038)
        .. controls (0.7178628,0.6953911) and (0.7127248,0.7014888) .. (0.7071068,0.7071068)
      }
      \drawlobes{0,90,180,270}
      \node[touch] at (45:0.30163892) {};
      \node[touch] at (135:0.30163892) {};
      \node[touch] at (225:0.30163892) {};
      \node[touch] at (315:0.30163892) {};
    \end{scope}
    \node at (0,-2.78) {$n=4,\quad p_c\simeq 0.12069$};
  \end{scope}
\end{tikzpicture}
\caption{First self-contact along the rigidly rotating branches $a=c$.
The limiting profiles are computed at the same area $\pi R^2$ and drawn
to a common scale. Dots indicate quadratic tangencies, one at the origin
for $n=2$ and one on each ray of maximum radius for $n=3,4$.
The values of $p_c$ for $n=3,4$ are numerical approximations.}
\label{fig:rigid-contact}
\end{figure}

Figure~\ref{fig:rigid-contact} shows the limiting profiles for $n=2,3,4$.
For $n=2$ we solve $I(b_*)=0$. For $n=3,4$ we follow $b(p)$ from
$p=1$ and solve
\[
 \Theta(b,p)=\frac{\pi}{n},\qquad H_{b,p}(y_-)=0,\qquad
 \theta_p(y_-)=\frac{\pi}{n},
\]
where $y_-$ is the smaller interior zero of $H_{b,p}$. The contact radius
is $Ay_-$, whereas the minimum radius is $Ap_c$. In units of $A$ the
contact radii are approximately $0.22219$ and $0.30164$, respectively.
To draw the arcs we put $X=x/A$, $\tau=s/A$ and integrate
\[
 \frac{\mathrm d X}{\mathrm d\tau}=(\cos\phi,\sin\phi),\qquad
 \frac{\mathrm d\phi}{\mathrm d\tau}=\frac{2}{1+p}-2b(1+p^2)+4b|X|^2
\]
from $X(0)=(p,0)$, $\phi(0)=\pi/2$, at the limiting values of $p$ and $b$.
For $n=2,3,4$ these values of $b$ are approximately $1.68477$,
$2.32141$ and $2.71896$, respectively. The remaining arcs follow by
reflection and rotation.

\part{Affine vorticity}\label{part:affine}
\section{The bifurcation speeds for an affine vorticity law}\label{sec:affine-local}

We return to \eqref{eq:law} and fix $a$ and $\mu$ with $\mu>-\lambda_D$.
There are two points to be addressed. We must first verify the separation
property \eqref{eq:separation} for the Dirichlet--Neumann eigenvalues in
\eqref{eq:intro-speeds}. We must then estimate the conformal derivative
in terms of the wave speed and a weaker norm of the map.

For the first question we regard the square of the angular frequency as
a continuous parameter. The normal derivative at the circle can be
expressed as the minimum of an integral which is affine in this parameter.

\begin{lemma}\label{lem:spectral-order}
The numbers $K_j$ are positive for $j\geq2$ and $K_j/(j^2-1)$ is
strictly decreasing in $j$. Moreover, as $j\to\infty$,
\begin{equation}\label{eq:high-mode}
 \nu_j=\frac jR+O(j^{-1}),\qquad
 K_j=\frac{4b_\mu^2}{R^2}j+O(1).
\end{equation}
\end{lemma}

\begin{proof}
For $\eta\geq1$, consider
\[
 E(\eta)=\min_{f(R)=1}\int_0^R
  \left(r|f'|^2+\frac{\eta}{r}|f|^2+\mu r|f|^2\right)\dd r,
\]
where $\int_0^R(r|f'|^2+r^{-1}|f|^2)\dd r<\infty$. At $\eta=1$,
coercivity on variations vanishing at $R$ follows by applying the
Dirichlet eigenvalue inequality in $B_R$ to $f(r)\cos\theta$ with
$f(R)=0$. The same holds for all $\eta\geq1$, so there is a unique
minimiser. For $\eta=j^2$ it is $\zeta_j$, and integration by parts
gives $E(j^2)=R\nu_j$.

Observe that $E$ is strictly increasing, as is seen by testing the
smaller parameter with the minimiser for the larger one. It is also
concave, being the infimum of affine functions of $\eta$. Equality
in the concavity inequality at an interior point would give a common
minimiser for two different parameters. Subtraction of the two
Euler--Lagrange equations would then give $f=0$, in contradiction
with $f(R)=1$. Thus $E$ is strictly concave. The first two assertions
follow by considering the slopes of the secants from $(1,E(1))$.

For large $j$ we have
\[
 \sqrt{j^2+\min(0,\mu)R^2}\ \leq E(j^2)
 \leq j+\frac{\mu R^2}{2j+2}.
\]
Indeed, the upper bound follows by taking $f=(r/R)^j$. For the lower
bound replace $j^2+\mu r^2$ by $d^2=j^2+\min(0,\mu)R^2$ in the
integrand. The resulting minimum is attained at $(r/R)^d$ and
equals $d$. This proves \eqref{eq:high-mode}.
\end{proof}

This proves \eqref{eq:separation} for the affine law. Hence the local
curves of theorem~\ref{th:2d} admit the continuation of theorem~\ref{th:conf-global}.
By proposition~\ref{prop:return} a return to a circle at a different speed
can occur only at the second root of the original mode.
It follows from \eqref{eq:high-mode} and \eqref{eq:crit2} that all
sufficiently large modes have two simple roots and
\begin{equation}\label{eq:speed-asymptotics}
 c_j^\pm=a\pm\frac{R}{2b_\mu}\sqrt{Sj}+O(j^{-1/2}).
\end{equation}
In particular, only finitely many critical speeds lie in any bounded
interval.

\section{Global bifurcation for the affine law}\label{sec:affine-global}

\subsection{An estimate for the conformal derivative}

In the pressure estimate of section~\ref{sec:speed} we used the fact
that the skew part of the velocity gradient is $aJ$. For the affine
law it is $(a+\mu\psi/2)J$. We retain the speed in the estimate and
ask how little regularity of the map itself is needed for compactness.

\begin{lemma}\label{lem:weak-compact}
Fix $0<\gamma<1$. Suppose that a family of solutions satisfies
\begin{equation}\label{eq:weak-bound}
 |c|+\|Z\|_{C^{0,\gamma}(\Circle)}
       +\left\|1/Z'\right\|_{L^\infty(\Circle)}\leq K .
\end{equation}
Then $\|Z'\|_{L^\infty(\Circle)}$ is bounded by a constant depending only on $K,\gamma$ and
the fixed parameters of the problem.
\end{lemma}

\begin{proof}
The letter $C$ will denote constants depending only on the quantities
in the statement. We first show that the Bernoulli constant is bounded
above. For this purpose we shall use only the uniform bound on $Z$ in
\eqref{eq:weak-bound}, together with the bounds on $c$ and $1/Z'$.

Put $q=\partial_r\widehat\psi|_\Circle$. The Dirichlet problem on $D$,
the area constraint and \eqref{eq:gap} give
\[
 \|\psi\|_{H^1(D)}\leq C .
\]
We also have $\|\psi\|_{L^\infty(D)}\leq C$. In fact, every drop lies in a fixed ball by
\eqref{eq:weak-bound}. In this ball solve the zero boundary value problem for $-\Delta$ with
right-hand side $|2(a-c)+\mu\psi|$ extended by zero outside $D$. The solution dominates both
$\psi$ and $-\psi$ in $D$, and is uniformly bounded by the $W^{2,2}$ estimate on the ball.

For $\zeta\in\Circle$ put $P_\zeta(z)=(1-|z|^2)/|\zeta-z|^2$. Green's
formula on the disk applied to \eqref{eq:conformal-pullback} gives
\begin{equation}\label{eq:qestimate}
 |q(\zeta)|\leq C\int_\Disk P_\zeta(z)|Z'(z)|^2\dd A(z),
\end{equation}
where $\dd A$ denotes plane area. We need this estimate at just one
point. Choose $\zeta$ so that
\[
 x_0=Z(\zeta),\qquad d=|x_0|=\min_{\Circle}|Z|,\qquad
 s_0=|Z'(\zeta)|.
\]
The disk of radius $d$ about the origin is contained in $D$. Thus $d\leq R$
and at the point of tangency
\begin{equation}\label{eq:nearest-normal}
 \nu(x_0)=\frac{x_0}{d}=\frac{\zeta Z'(\zeta)}{s_0},\qquad
 \kappa(x_0)\leq\frac1d .
\end{equation}
Indeed, the second arclength derivative of $|x|^2$ at this minimum
is $2(1-d\kappa(x_0))$.

Consider the holomorphic function
\[
 F(z)=\frac{x_0}{\zeta}\frac{z}{Z(z)}
\]
with its removable singularity at zero filled in. We have $|F|\leq1$
by the maximum principle, and $F(\zeta)=1$. If $F$ is constant, then
$Z(z)=Rz$ and the assertion is immediate. Otherwise Hopf's lemma applied
to $1-\Re F$ and \eqref{eq:nearest-normal} give
\[
 0<\eta:=\zeta F'(\zeta)=1-\frac{s_0}{d}<1,\qquad
 K^{-1}\leq s_0\leq d\leq R .
\]
By the Schwarz--Pick inequality at $z$ and $r\zeta$,
\[
 \frac{|1-\overline{F(r\zeta)}F(z)|^2}{1-|F(z)|^2}
 \leq \frac{1-|F(r\zeta)|^2}{1-r^2}
       \frac{|1-r\bar\zeta z|^2}{1-|z|^2}.
\]
Letting $r\uparrow1$ gives
\begin{equation}\label{eq:julia-drop}
 \frac{|1-F(z)|^2}{1-|F(z)|^2}\leq\frac{\eta}{P_\zeta(z)} .
\end{equation}

Put $E_\tau=\{z\in\Disk:P_\zeta(z)>\tau\}$ for $\tau>0$.
If $\tau>1$ and $z\in E_\tau$, both $z/\zeta$ and $F(z)$ belong to the disk
with centre $\tau/(1+\tau)$ and radius $1/(1+\tau)$, by
\eqref{eq:julia-drop}. Consequently
\[
 |Z(z)-x_0|=d\,\frac{|z/\zeta-F(z)|}{|F(z)|}
     \leq\frac{2d}{\tau-1}.
\]
Univalence and the area constraint now give
\begin{align}
 \int_\Disk P_\zeta |Z'|^2\dd A
 &=\int_0^\infty |Z(E_\tau)|\dd\tau \notag\\
 &\leq\pi R^2+\int_1^\infty
       \min\left\{\pi R^2,\frac{4\pi d^2}{(\tau-1)^2}\right\}\dd\tau
   =\pi R^2+4\pi Rd .\label{eq:poisson-area}
\end{align}
The last integral was split at $\tau=1+2d/R$. Thus \eqref{eq:qestimate} gives $|q(\zeta)|\leq C$.
Evaluating the boundary condition at $x_0$, we obtain
\[
 B=\sigma\kappa(x_0)+\frac{q(\zeta)^2}{2s_0^2}-\frac{c^2d^2}{2}
 \leq\frac{\sigma}{d}+\frac{q(\zeta)^2}{2s_0^2}\leq C .
\]
In particular \eqref{eq:BA} and the energy estimate give $L+|B|\leq C$.

We turn to the maximum of the conformal derivative. Put
$M=\max\{2,\|Z'\|_{L^\infty(\Circle)}\}$. Dropping the non-positive
term $-q^2/(2s)$ in the expression for $\sigma |D_\theta|h$ in
\eqref{eq:weighted}, we find
\begin{equation}\label{eq:upper-log}
 |D_\theta|h\leq CM .
\end{equation}
Since $r\partial_r\Re g$ is harmonic with boundary values $|D_\theta|h$,
the same upper bound holds in the disk. Suppose $M>2$ and take
$\xi\in\Circle$ with $|Z'(\xi)|=M$. For $1/2<r<1$ we have
\[
 \log\frac{M}{|Z'(r\xi)|}
   =\int_r^1\partial_\rho\Re g(\rho\xi)\dd\rho
   \leq CM(1-r).
\]
On the other hand, subtracting $Z(\xi)$ in Cauchy's formula gives
\begin{equation}\label{eq:cauchy-bound}
 |Z'(r\xi)|\leq C\int_0^\pi
       \frac{t^\gamma}{(1-r)^2+t^2}\dd t\leq C(1-r)^{\gamma-1}.
\end{equation}
Taking $r=1-M^{-1}$ yields $M\leq C|Z'(r\xi)|\leq CM^{1-\gamma}$.
This proves the lemma for every $0<\gamma<1$.
\end{proof}

\begin{remark}
In fact a uniform bound and a common modulus of continuity $\omega$ for
the boundary maps suffice in place of the H\"older bound. With the same
choice of $r$, Cauchy's formula gives
\[
 1\leq C\int_0^{\pi M}\frac{\omega(v/M)}{1+v^2}\dd v .
\]
The right hand side tends to zero if $M\to\infty$, by dominated
convergence. Thus the estimate also holds for any relatively compact
family of boundary maps in $C^0(\Circle)$, provided $|c|$ and
$\|1/Z'\|_{L^\infty(\Circle)}$ stay bounded.
\end{remark}

\subsection{Continuation in the conformal variables}

\begin{proof}[\normalfont\bfseries Proof of theorem~\ref{th:main}]
Lemma~\ref{lem:spectral-order} supplies \eqref{eq:separation}. The construction
in theorem~\ref{th:conf-global} and proposition~\ref{prop:return} gives the
curve, its symmetries and the restriction on returns. As in the proof of
theorem~\ref{th:constant}, \eqref{eq:conformal-area} gives the prescribed
area, lemma~\ref{lem:disk-linearisation} gives the expansion of $Z_t$ and
theorem~\ref{th:planar-analytic} gives analyticity of the free boundary.

Suppose the curve is non-periodic. Let $|t_k|\to\infty$ with $|c_{t_k}|$
and $\chi(Z_{t_k})^{-1}$ bounded. If a subsequence of the boundary maps
converges uniformly, the maps on that subsequence are uniformly bounded
and equicontinuous. Letting the two angles approach one another in
\eqref{eq:chord-arc} gives $\min s\geq\chi(Z)$. By
lemma~\ref{lem:weak-compact} and the remark following it, $\max s$ stays
bounded as well. Since $h=\log s-\mean{\log s}$, lemma~\ref{lem:conf-compact}
puts the subsequence in a single $Q_N$. This contradicts
theorem~\ref{th:conf-global}. Finally, if \eqref{eq:main-alternative} were
to fail for some $0<\gamma<1$, the Arzel\`a--Ascoli theorem would give
just such a uniformly convergent subsequence.
\end{proof}

\subsection{The connected component of non-circular solutions}

Fix $n$ and $c_*=c_n^\pm$ as in theorem~\ref{th:main}.
Let $\mathscr C_*$ be the connected component through $(c_*,0)$ of the closure, relative to
$\R\times\mathcal U$, of the non-circular solutions of \eqref{eq:conformal-compact}. Unlike
an analytic continuation, $\mathscr C_*$ may contain other arcs of solutions which meet the
one we have constructed.

\begin{proposition}\label{prop:no-compact-return}
Either $\mathscr C_*$ contains a different critical disk or, for every $0<\gamma<1$,
\begin{equation}\label{eq:degree-escape}
 \sup_{(c,h)\in\mathscr C_*}
  \left(|c|+\|Z_h\|_{C^{0,\gamma}(\Circle)}+\chi(Z_h)^{-1}\right)=\infty .
\end{equation}
When $a=0$, \eqref{eq:degree-escape} holds whether or not the component contains a different disk.
\end{proposition}

\begin{proof}
If \eqref{eq:degree-escape} fails for one $\gamma$, lemmas~\ref{lem:weak-compact} and
\ref{lem:conf-compact} put the entire component in some $Q_N$. It is then compact, since it
is relatively closed in the solution set. To see that it must meet another disk, choose
$0<\delta<\min_{\mathscr C_*}\chi(Z_h)$ and apply the global theorem of Rabinowitz on an
open set, in the form of \cite[theorem~5.1]{WWGlobal}, to
\[
 \{(c,h)\in\R\times X:\chi(Z_h)>\delta\}.
\]
The map $\mathcal K$ is compact by lemma~\ref{lem:map}, and a single eigenvalue changes sign
at $c_*$ by \eqref{eq:conformal-spectrum} and transversality. Thus the crossing number is
odd. The component obtained by taking the closure in the ambient space lies in $\mathscr
C_*$, since its finite limit points satisfy $\chi\geq\delta>0$. It can neither be unbounded
nor meet the boundary $\chi=\delta$. It must therefore meet a second disk, necessarily a
critical one by the implicit function theorem.

Suppose now that $a=0$ and that $\mathscr C_*$ is compact. As in
proposition~\ref{prop:return}, the only solution at $c=0$ is a regular point of the trivial
family and is outside the closure defining $\mathscr C_*$. The speeds on the component have
the same sign by connectedness. By \eqref{eq:speed-asymptotics} there are only finitely many
critical disks on this component. Choose one for which the mode $j$ is largest. Since $j$ is
a multiple of $m$, the space $X_j$ is contained in $X_m$. The component through this disk in
the smaller space is contained in $\mathscr C_*$ and is compact. Both roots for mode $j$ are
simple. Applying the preceding argument in $X_j$ gives a second disk of mode a multiple of
$j$. By maximality this mode must equal $j$, but the two speeds of that mode have opposite
signs. This contradiction proves the assertion.
\end{proof}

\begin{corollary}\label{cor:constant-component}
For $\mu=0$, if $\mathscr C_*$ contains no other critical disk, or if
$a=0$, then for every $1/2<\gamma<1$,
\[
 \sup_{(c,h)\in\mathscr C_*}
 \left(\|Z_h\|_{C^{1,\gamma}(\Circle)}+\frac{1}{\chi(Z_h)}\right)=\infty .
\]
\end{corollary}

\begin{proof}
If the sum were bounded, so would be $\|h\|_{C^{0,\gamma}}$, since
$\min|Z_h'|\geq\chi(Z_h)$. Each circle in the component is critical
by the implicit function theorem. Lemma~\ref{lem:connected-speed} would
bound the speeds, contradicting \eqref{eq:degree-escape}.
\end{proof}

\section{Continuation in the class of radial graphs}\label{sec:radial}

In the conformal formulation the interface may overturn. It is of interest to ask how far
one can continue the solutions of theorem~\ref{th:2d} if one requires the interface to be a
radial graph. There is a simple geometrical quantity associated with this question. Indeed,
writing $x=\rho(\theta)e_r(\theta)$ and denoting the exterior unit normal by $\nu$, we have
\begin{equation}\label{eq:radial-angle}
 \frac{x\cdot\nu}{|x|}
 =\frac{\rho}{\sqrt{\rho^2+(\rho')^2}}
 =\frac{1}{\sqrt{1+((\log\rho)')^2}} .
\end{equation}
We shall show that, for waves of bounded speed, a positive lower bound for
\eqref{eq:radial-angle} suffices for compactness. In particular, we shall not need to assume
a H\"older bound on the tangent to the interface.

\subsection{The equation in polar coordinates}

Fix $n\geq 2$ and let $\mathcal X_n$ consist of the even, $2\pi/n$-periodic functions in
$C^{2,\alpha}(\Circle)$ of mean zero. For $f\in\mathcal X_n$ with $\mean{f^2}<R^2$, put
\begin{equation}\label{eq:global2-chart}
 \overline\rho(f)=\sqrt{R^2-\mean{f^2}},\qquad
 \rho(f)=\overline\rho(f)+f .
\end{equation}
Whenever $\rho(f)>0$, the domain $D_f$ bounded by $\rho(f)e_r$ has area
$\pi\mean{\rho(f)^2}=\pi R^2$. Conversely, given any such radial graph, we recover $f$ by
subtracting the mean of its radius. We shall work on the open sets
\[
 \mathcal O_\delta=\{f\in\mathcal X_n:\mean{f^2}<R^2,\ \min\rho(f)>\delta\},
 \qquad \mathcal O=\bigcup_{0<\delta<R}\mathcal O_\delta .
\]

Let $T=T_{\mu,D_f}$ be the solution of
\begin{equation}\label{eq:global2-torsion}
 (\Delta-\mu)T=1\quad\text{in }D_f,\qquad T=0\quad\text{on }\partial D_f,
\end{equation}
and set $B_f(\theta)=\partial_\nu T(\rho(f)(\theta)e_r(\theta))$. Recall that
$\psi=2(a-c)T$. The Faber--Krahn inequality gives the same coercivity constant
$\min\{1,1+\mu/\lambda_D\}$ for all $f\in\mathcal O$. In particular, testing
\eqref{eq:global2-torsion} against $T$ and using the area constraint, we have
\begin{equation}\label{eq:radial-energy}
 \|T\|_{H^1(D_f)}\leq C(R,\mu).
\end{equation}

We record the dependence of $B_f$ on the shape of the drop. For $f\in\mathcal O_\delta$ let
$d=\delta/(2R)$ and take a smooth non-decreasing function $\eta$ on $[0,R]$ which is zero
near $0$ and one near $R$. The map
\begin{equation}\label{eq:global2-pullback}
 \Theta_f(re_r)=r\left[d+\left(\frac{\rho(f)}{R}-d\right)\eta(r)\right]e_r,
 \qquad \Theta_f(0)=0 ,
\end{equation}
is a diffeomorphism of $\overline{B_R}$ onto $\overline{D_f}$. In fact, both the radial
derivative of the new radius and its ratio to $r$ are bounded below by $d$. The product of
these two quantities is the Jacobian $j_f$ of $\Theta_f$. Writing $L_f=D\Theta_f$, $A_f=j_f
L_f^{-1}L_f^{-T}$ and $V=T\circ\Theta_f$, we obtain
\begin{equation}\label{eq:radial-divergence}
 \Div(A_f\nabla V)=j_f(1+\mu V)\quad\text{in }B_R,\qquad
 V=0\quad\text{on }\partial B_R .
\end{equation}
Here $B_f$ is the scalar product of $\nu$ with $L_f^{-T}\nabla V$ at the corresponding boundary points.

Suppose that $\|f\|_{C^{k,\gamma}}\leq M$, where $k=1,2$ and $0<\gamma<1$. Then
\begin{equation}\label{eq:radial-trace}
 \|B_f\|_{C^{k-1,\gamma}}\leq C(M,\delta,\gamma,R,\mu).
\end{equation}
Indeed, $A_f$ is uniformly elliptic and $A_f,j_f$ are bounded in $C^{k-1,\gamma}$. By
\eqref{eq:radial-energy}, $V$ is bounded in $H^1(B_R)$ and hence in every finite $L^p(B_R)$.
Let $W$ solve $\Delta W=j_f(1+\mu V)$ in $B_R$ with zero boundary values. Taking
$p>2/(1-\gamma)$, the $W^{2,p}$ estimate gives a bound for $\nabla W$ in $C^{0,\gamma}$. We
may thus apply the divergence form Schauder estimate to \eqref{eq:radial-divergence} with
right-hand side $\Div(\nabla W)$. This gives a $C^{1,\gamma}$ bound for $V$. When $k=2$,
expanding the divergence and applying the Schauder estimate once more gives a $C^{2,\gamma}$
bound. This proves \eqref{eq:radial-trace}. Moreover, the operator
$\Div(A_f\nabla\,\cdot\,)-\mu j_f$ with zero boundary values is an isomorphism from
$C^{2,\alpha}_0(\overline{B_R})$ to $C^{0,\alpha}(\overline{B_R})$, where the subscript
denotes zero trace. Analyticity of inversion and \eqref{eq:global2-pullback} now show that
$f\mapsto B_f$ is real analytic from $\mathcal O$ to $C^{1,\alpha}(\Circle)$.

For brevity write $\rho=\rho(f)$. The curvature is $\kappa=M_f-P_f f''$, where
\[
 M_f=\frac{\rho^2+2(\rho')^2}{(\rho^2+(\rho')^2)^{3/2}},\qquad
 P_f=\frac{\rho}{(\rho^2+(\rho')^2)^{3/2}} .
\]
Consequently the boundary equation in \eqref{eq:2d} reads $N(c,f)-P_f f''=B/\sigma$, with
\[
 N(c,f)=M_f+\frac{2(a-c)^2B_f^2-\frac12c^2\rho^2}{\sigma}.
\]
Dividing by $P_f$ and taking the mean determines the Bernoulli constant. More precisely, if
$\mathcal I$ denotes the inverse of $\partial_\theta^2$ on functions of mean zero, with its
values also of mean zero, we obtain
\begin{equation}\label{eq:global2-compact}
 \begin{aligned}
 \mathcal F_{\mathrm{rad}}(c,f)&=f-\mathcal K_{\mathrm{rad}}(c,f)=0,\\
 \mathcal K_{\mathrm{rad}}(c,f)&=\mathcal I\big[P_f^{-1}(N(c,f)-b(c,f))\big],\qquad
 b(c,f)=\frac{\mean{P_f^{-1}N(c,f)}}{\mean{P_f^{-1}}}.
 \end{aligned}
\end{equation}
Conversely, differentiating twice recovers the boundary equation with $B=\sigma b(c,f)$.
Uniqueness in \eqref{eq:global2-torsion} implies that $B_f$ has the symmetries of $f$. Thus
$\mathcal K_{\mathrm{rad}}$ maps $\R\times\mathcal O$ analytically into $\mathcal X_n$. By
\eqref{eq:radial-trace} with $k=2$, it takes bounded subsets of $\R\times\mathcal O_\delta$
into bounded subsets of $C^{3,\alpha}(\Circle)$, which are relatively compact in $\mathcal
X_n$.

\subsection{An estimate in terms of the angle of the normal}

\begin{lemma}\label{lem:radial-compact}
For any $M>0$ the set of solutions of \eqref{eq:global2-compact} in $\R\times\mathcal O$ for which
\begin{equation}\label{eq:radial-bound}
 |c|+\|(\log\rho)'\|_{L^\infty}\leq M
\end{equation}
is compact in $\R\times\mathcal X_n$.
\end{lemma}

\begin{proof}
Since $\mean{\rho^2}=R^2$, the radius assumes the value $R$ at some point. Integrating
$(\log\rho)'$ along the shorter of two arcs and using \eqref{eq:radial-angle}, we find
\[
 Re^{-\pi M}\leq\rho\leq Re^{\pi M},\qquad
 |\rho'|\leq M\rho,\qquad x\cdot\nu\geq d_0>0 .
\]
Here and below the constants are uniform over the family in \eqref{eq:radial-bound}. The
difficulty is that these bounds do not yet allow us to use \eqref{eq:radial-trace}. We shall
first estimate the integral of $B_f^2$ over a short arc.

Write $D=D_f$. We claim that, for some $\beta\in(1/2,1)$ independent of $D$,
\begin{equation}\label{eq:radial-decay}
 |T(x)|\leq C|x-x_0|^\beta,\qquad x\in D,\quad x_0\in\partial D .
\end{equation}
First, $T$ and $\Delta T$ are uniformly bounded. To see this, solve the Poisson equation for
$-\Delta$ in a fixed ball containing every $\overline D$, with right-hand side $|1+\mu T|$
extended by zero and with zero boundary values. Its solution dominates both $T$ and $-T$ in
$D$ and is bounded by \eqref{eq:radial-energy} and the $W^{2,2}$ estimate in two dimensions.

Each $x_0=\rho(\theta_0)e_r(\theta_0)$ is the vertex of an exterior cone of uniform opening
about the ray directed by $e_r(\theta_0)$. Indeed, moving a distance $t$ in a direction
making a small angle $\omega$ with this ray increases the radius by at least $t\cos\omega$
and changes the polar angle by at most $t|\sin\omega|/\rho(\theta_0)$. The bound on $\rho'$
gives the assertion. In polar coordinates $(r,\varphi)$ about $x_0$, with axis directed
towards the origin, $D$ therefore lies in $|\varphi|\leq\omega_0$ for some $\omega_0<\pi$.
Choose $1/2<\beta<1$ with $\beta\omega_0<\pi/2$. The function
\[
 C_1r^\beta\cos(\beta\varphi)-\tfrac14\|\Delta T\|_{L^\infty(D)}r^2
\]
is non-negative on $\overline D$ for $C_1$ sufficiently large, since the diameters are
uniformly bounded. Its negative Laplacian is $\|\Delta T\|_{L^\infty(D)}$ in $D$. Comparison
with $\pm T$ proves \eqref{eq:radial-decay}.

For $0<r<1$, take a smooth cut-off $\eta_r$ equal to one on $B_r(x_0)$ and supported in
$B_{2r}(x_0)$, with $0\leq\eta_r\leq1$ and $|\nabla\eta_r|\leq C/r$. Testing
\eqref{eq:global2-torsion} against $\eta_{2r}^2 T$ and using \eqref{eq:radial-decay}, we
obtain
\[
 \int_{D\cap B_{2r}(x_0)}|\nabla T|^2
 \leq C\int_{D\cap B_{4r}(x_0)}(r^{-2}T^2+|T|\,|\Delta T|)
 \leq Cr^{2\beta}.
\]
We now make use of the two-dimensional Rellich identity. With $Y=2(x\cdot\nabla T)\nabla
T-x|\nabla T|^2$, one has $\Div Y=2(x\cdot\nabla T)\Delta T$ and
$Y\cdot\nu=(x\cdot\nu)(\partial_\nu T)^2$ on $\partial D$. Hence
\begin{align*}
 d_0\int_{\partial D\cap B_r(x_0)}(\partial_\nu T)^2\dd s
 &\leq\int_D \big(\nabla\eta_r\cdot Y+2\eta_r(x\cdot\nabla T)\Delta T\big)\dd x\\
 &\leq C(r^{2\beta-1}+r^{1+\beta}).
\end{align*}
It is here that the strict inequality $\beta>1/2$ is important.

Put $\gamma=2\beta-1$. The speed of the parametrisation
$\theta\mapsto\rho(\theta)e_r(\theta)$ is bounded above and away from zero. Thus, for every
interval $I$ of sufficiently small length,
\begin{equation}\label{eq:radial-arc}
 \int_I B_f^2\dd\theta\leq C|I|^\gamma .
\end{equation}
Covering the circle by finitely many such intervals gives a uniform integral bound. Since
$P_f$ is bounded above and away from zero, the formula for $b(c,f)$ in
\eqref{eq:global2-compact} now gives $|b(c,f)|\leq C$. Using $f''=P_f^{-1}(N-b)$ and
\eqref{eq:radial-arc}, we conclude that
\[
 \int_I |f''|\dd\theta\leq C|I|^\gamma .
\]
In particular, $f$ is bounded in $C^{1,\gamma}$. Applying \eqref{eq:radial-trace} with $k=1$
and using the equation for $f''$ gives a $C^{2,\gamma}$ bound. This bounds $f$ in
$C^{1,\alpha}$ for the original exponent $\alpha$, so the same argument gives the
$C^{2,\alpha}$ bound. Compactness now follows from \eqref{eq:global2-compact}, the uniform
positive lower bound on $\rho$ and continuity of \eqref{eq:radial-bound} in
$\R\times\mathcal X_n$.
\end{proof}

\subsection{The global continuum}

\begin{theorem}\label{th:global2}
Fix $a\in\R$, $\mu>-\lambda_D$ and $n\geq2$. Suppose $\mathcal D_n>0$ and let $c_*$ be
either of the speeds $c_n^\pm$ in \eqref{eq:crit2}. Denote by $\mathcal C_*$ the connected
component containing $(c_*,0)$ of the closure in $\R\times\mathcal O$ of the non-circular
solutions of \eqref{eq:global2-compact}. Then $\mathcal C_*$ contains the local bifurcating
curve and at least one of the following alternatives holds.
\begin{enumerate}
 \item[(a)] $\displaystyle\sup_{(c,f)\in\mathcal C_*}|c|=\infty$.
 \item[(b)] $\displaystyle\inf_{(c,f)\in\mathcal C_*}\ \min_{x\in\partial D_f}
                  \frac{x\cdot\nu}{|x|}=0$.
 \item[(c)] $\mathcal C_*$ contains a second disk $(c_1,0)$, $c_1\ne c_*$. There is a unique $j\in n\mathbb N$ for which $\lambda_j(c_1,a,\mu)=0$.
\end{enumerate}
\end{theorem}

\begin{proof}
Let $g\in\mathcal X_n$. Since $D\overline\rho(0)g=0$, the normal
displacement of the circle induced by $g$ is $g$ itself. Denote by
$\mathcal B_c g$ the expression in \eqref{eq:normal-shape-residual}
at the disk with $f=g$, and put $\Pi v=v-\mean{v}$. At $f=0$ we have
$P_0=R^{-2}$ and $N(c,0)=b(c,0)$. Consequently the terms containing
the variation of $P_f^{-1}$ cancel on differentiating the quotient
defining $b(c,f)$, so $D_f b(c,0)g=\mean{D_fN(c,0)g}$. Since
$\mathcal B_c g=\sigma(D_fN(c,0)g-R^{-2}g'')$ and $\mathcal I g''=g$,
we obtain
\[
 D_f\mathcal F_{\mathrm{rad}}(c,0)g
    =-\frac{R^2}{\sigma}\mathcal I\Pi\mathcal B_c g .
\]
Taking the $j$th cosine coefficient in \eqref{eq:stream-shape-derivative}
gives $[\psi'[g](r,\cdot)]_j=-\psi_0'(R)\zeta_j(r)[g]_j$.
Substitution in \eqref{eq:normal-shape-residual} yields
$[\mathcal B_c g]_j=\lambda_j(c,a,\mu)[g]_j$. Hence, for every
$g\in\mathcal X_n$,
\begin{equation}\label{eq:radial-spectrum}
 [D_f\mathcal F_{\mathrm{rad}}(c,0)g]_j
  =\frac{R^2}{\sigma j^2}\lambda_j(c,a,\mu)[g]_j,
 \qquad j\in n\mathbb N .
\end{equation}
At $c=c_*$ only the multiplier for $j=n$ vanishes, by
\eqref{eq:global2-normalized-spectrum}. Uniqueness of Fourier
coefficients for even functions of mean zero therefore gives
\[
 \ker D_f\mathcal F_{\mathrm{rad}}(c_*,0)
      =\operatorname{span}\{e_n\},\qquad
 \operatorname{Ran}D_f\mathcal F_{\mathrm{rad}}(c_*,0)
      =\{g\in\mathcal X_n:[g]_n=0\}.
\]
Indeed, \eqref{eq:radial-spectrum} gives the inclusion of the range
in the indicated hyperplane. Equality follows since the derivative
is Fredholm of index zero and the kernel is one dimensional.
Finally,
\[
 [\partial_c D_f\mathcal F_{\mathrm{rad}}(c_*,0)e_n]_n
 =\frac{R^2}{\sigma n^2}\partial_c\lambda_n(c_*,a,\mu)
 =\mp\frac{2R^3}{\sigma n^2}\sqrt{\mathcal D_n}\ne0 .
\]
Thus the transversality condition holds and the crossing is odd.
The simple eigenvalue theorem \cite{CR} gives a unique local curve
of non-trivial solutions, parametrised by $[f]_n$.

We verify that this parameter gives the same waves as the conformal
parameter in theorem~\ref{th:2d}. Write $Z_t=Z_{h(t)}$ and, for small
$|t|$, put
\[
 L_t(\vartheta)=\log\left(\frac{e^{-i\vartheta}Z_t(e^{i\vartheta})}{R}\right),\qquad
 \Theta_t=\Id+\Im L_t,\qquad r_t=R\exp(\Re L_t).
\]
The logarithm is taken near $1$. By \eqref{eq:main-tangent},
\begin{equation}\label{eq:angle-conversion}
 L_t(\vartheta)=\frac{t}{n+1}e^{in\vartheta}+O(t^2)
 \qquad\text{in }C^{2,\alpha}(\Circle).
\end{equation}
In particular $\Theta_t'\geq1/2$, and $\Theta_t$ is a lift of a
diffeomorphism of the circle. Differentiating the inverse relation
twice gives uniform $C^{2,\alpha}$ bounds on $\Theta_t^{-1}-\Id$.
Hence $\rho_t=r_t\circ\Theta_t^{-1}$ satisfies
$\|\rho_t-R\|_{C^{2,\alpha}}=O(|t|)$. By \eqref{eq:main-symmetry}
the function $\rho_t$ is even and $2\pi/n$-periodic. The area identity
$\mean{\rho_t^2}=R^2$ now gives $f_t=\rho_t-\mean{\rho_t}\in\mathcal O$
and $\rho(f_t)=\rho_t$ in \eqref{eq:global2-chart}. Thus $(c(t),f_t)$
solves \eqref{eq:global2-compact}.

To compare the two parameters it suffices to change variables in one
Fourier coefficient. We obtain
\begin{align*}
 [f_t]_n
 &=\frac1\pi\int_0^{2\pi}
   (r_t(\vartheta)-R)\cos(n\Theta_t(\vartheta))\Theta_t'(\vartheta)
       \dd\vartheta\\
 &=\frac{R}{n+1}t+O(t^2)
\end{align*}
by \eqref{eq:angle-conversion}. The integral is real analytic in $t$,
since $r_t$ and $\Theta_t-\Id$ depend analytically on $t$ before
inversion of the angular variable. Its derivative at zero is non-zero.
Thus $t\mapsto [f_t]_n$ is a local analytic diffeomorphism. Both halves
of the radial curve are accounted for, by local uniqueness in
$\mathcal X_n$.

Suppose that neither (a) nor (b) holds. By \eqref{eq:radial-angle} and
lemma~\ref{lem:radial-compact}, $\mathcal C_*$ is compact in $\R\times\mathcal O$, since it
is relatively closed there. Choose $\delta>0$ so small that $\min\rho(f)>\delta$ throughout
$\mathcal C_*$. Apply the open-set version of the Rabinowitz theorem in
\cite[theorem~5.1]{WWGlobal} to $\R\times\mathcal O_\delta$. The component so obtained,
formed using the closure in $\R\times\mathcal X_n$, lies in $\mathcal C_*$. Indeed, at a
limit of these graphs $\min\rho\geq\delta$, and $\overline\rho=\mean{\rho}\geq\delta$ keeps
the square root in \eqref{eq:global2-chart} away from zero. Thus every such limit still
belongs to $\mathcal O$, and the inclusion follows by connectedness. The smaller component
can neither be unbounded nor meet the boundary of $\R\times\mathcal O_\delta$. It must
therefore meet the trivial family at a second point. At this point the implicit function
theorem precludes invertibility of the linearisation. Equations \eqref{eq:radial-spectrum}
and \eqref{eq:global2-normalized-spectrum} give the last assertion.
\end{proof}

Alternative (b) includes the possibility that the minimum radius tends to zero. Indeed, a
bound on $(\log\rho)'$ would give a positive lower bound for the radius by the area
constraint. If the minimum radius stays away from zero, (b) requires the slopes to become
unbounded. In either case the conclusion concerns the representation of the interface in
polar coordinates.

\begin{proposition}\label{prop:radial-escape}
Let $a=0$. Then at least one of (a) and (b) in theorem~\ref{th:global2} holds, even if the
component meets another disk. If, in addition, $n\geq3$ and the angular velocities on
$\mathcal C_*$ are bounded, $\mathcal C_*$ contains both a non-convex drop and a convex drop
having a point of zero curvature. This last conclusion also holds for arbitrary $a$ if
$n\geq3$, the speeds are bounded and the component contains no second disk.
\end{proposition}

\begin{proof}
At $c=0$, \eqref{eq:global2-torsion} gives $\psi=0$. By \eqref{eq:2d} the boundary has
constant curvature and hence is a circle. Symmetry fixes its centre and the area fixes its
radius. By \eqref{eq:radial-spectrum} the linearisation at this disk is invertible, so that
$\mathcal C_*$ cannot meet $c=0$. All speeds on $\mathcal C_*$ therefore have the sign of
$c_*$. In particular, if $\mu\ne0$, the vorticity is non-constant at every non-circular
solution on the component.

Suppose that (a) and (b) both fail. Only finitely many modes can occur at the disks of
$\mathcal C_*$, since $K_j=O(j)$ and \eqref{eq:aff} holds with bounded $c$. Choose such a
disk of largest mode $j$. Its speed is a simple root since $a=0$. Apply
theorem~\ref{th:global2} at this disk in $\mathcal X_j$. As $j$ is a multiple of $n$, the
new component is contained in $\mathcal C_*$ by connectedness. Consequently (c) holds on the
new component. The second disk must have mode $j$ by maximality, since its mode is a
multiple of $j$. But the two speeds of mode $j$ have opposite signs. This contradicts the
sign property just proved.

Finally, suppose $n\geq3$ and $D_f$ is convex. Let $L=\max\rho$. The orbit of a point at
distance $L$ from the origin spans a regular $n$-gon of inradius $L\cos(\pi/n)$ contained in
$\overline{D_f}$. Every supporting line to the drop is therefore at distance at least
$L\cos(\pi/n)$ from the origin. It follows that
\[
 \frac{x\cdot\nu}{|x|}\geq\cos(\pi/n)\qquad(x\in\partial D_f).
\]
For bounded angular velocities, (b) now implies the existence of a non-convex drop. When
$a\ne0$ and (c) is excluded, (b) follows directly from theorem~\ref{th:global2}. The minimum
curvature depends continuously on $f$, is positive at the disk and is negative for a
non-convex simple closed curve oriented counterclockwise. By connectedness it vanishes at
some member of $\mathcal C_*$. This member is convex, as its curvature is everywhere
non-negative.
\end{proof}

\subsection{Radial graphs of constant vorticity}

For constant vorticity there is also a version of theorem~\ref{th:global2}
which involves only the geometry of the radial graph.

\begin{corollary}\label{cor:radial-constant}
Let $\mu=0$ in theorem~\ref{th:global2}. For each $1/2<\gamma<1$ we may
replace alternative (a) by
\[
 \sup_{(c,f)\in\mathcal C_*}\|\rho(f)\|_{C^{1,\gamma}(\Circle)}=\infty .
\]
Alternatives (b) and (c) are unchanged. If $a=0$, either the displayed
supremum is infinite or (b) holds.
\end{corollary}

\begin{proof}
Suppose that the supremum is finite and $x\cdot\nu/|x|\geq\delta>0$.
We show that the normalised Riemann maps of these drops satisfy
a uniform bound on $\|h\|_{C^{0,\gamma}}$. By \eqref{eq:radial-angle},
$(\log\rho)'$ is bounded. Since $\mean{\rho^2}=R^2$, this bounds
$\rho$ above and away from zero.

Write $Z(e^{i\theta})=\rho(\Theta(\theta))e^{i\Theta(\theta)}$ with
$\Theta$ increasing, and set $F=zZ'/Z$, $F(0)=1$. This function has
no zeros on $\overline\Disk$. On the circle,
\[
 F=\Theta'\bigl(1-i(\rho'/\rho)\circ\Theta\bigr),\qquad
 |\arg F|\leq b=\arccos\delta<\pi/2 .
\]
The real part of $F$ is positive by the minimum principle. Choose $p>1$
with $pb<\pi/2$. The mean value property gives
$\cos(pb)\mean{|F|^p}\leq\mean{\Re F^p}=1$. Thus
$\Theta'=\Re F$ is bounded in $L^p$ and $\Theta$ has a uniform
H\"older bound of exponent $1-1/p$ on each period, after fixing the lift.
It follows that $\arg F$ is bounded in $C^{0,\gamma(1-1/p)}$.
Since $\log F(0)=0$, the Hilbert transform bounds $\log|F|$ in the
same space. Now $\Theta'$ is bounded in $L^\infty$, so a second
application of the argument bounds $\log|F|$ in $C^{0,\gamma}$.
The identity $\log|Z'|=\log|F|+(\log\rho)\circ\Theta$ gives the claim.

The speeds form an interval by connectedness of $\mathcal C_*$. By
\eqref{eq:radial-spectrum} and the implicit function theorem, each circle
on the component is critical in the $n$-fold class. The corresponding
normalised maps give solutions in $X_n$ by \eqref{eq:map-symmetry}.
Lemma~\ref{lem:connected-speed}, with $m=n$, now bounds the speeds. The result
now follows from theorem~\ref{th:global2} and proposition~\ref{prop:radial-escape}.
\end{proof}

\subsection{Monotonicity of the radius}

We return to the general law \eqref{eq:law}.
It is worth pointing out why the maximum principle for the interior problem does not
immediately yield monotonicity of the radius along the whole component. Suppose that a
non-circular solution satisfies $\rho'\leq0$ on $0<\theta<\pi/n$. Put $U=-T>0$. The angular
derivative $U_\theta$ satisfies $(\Delta-\mu)U_\theta=0$ in this sector, vanishes on the two
rays and has boundary values $-\rho' U_r\leq0$ on the free arc. Coercivity on the sector
follows by extending zero-trace functions by zero. The maximum principle then gives
$U_\theta<0$ in the interior, since the boundary values are not identically zero.

If $\rho'$ vanishes at an interior point of this arc, then $\rho''=0$ and $\rho'''\leq0$
there. The derivatives exist by \eqref{eq:global2-compact} and \eqref{eq:radial-trace}. At
this point $\nu=e_r$ and the boundary point lemma gives
\[
 \frac{\dd}{\dd\theta}(\partial_\nu U)=\partial_\nu U_\theta>0,\qquad
 \kappa'=-\frac{\rho'''}{\rho^2}\geq0 .
\]
Indeed, the term involving the derivative of the unit normal vanishes since $\nabla U$ is
normal to the boundary. As $\partial_\nu U<0$, the derivative of $(\partial_\nu U)^2$ is
strictly negative. The derivative of the centrifugal term vanishes, so for $c\ne a$ the
differentiated Bernoulli equation gives $\rho'''<0$, consistently with the assumed sign of
$\rho'$. This is the difficulty with a nodal argument in the presence of surface tension
discussed in \cite[remark~1.1]{MW}.

\appendix
\section{Regularity of the free boundary}\label{sec:regularity}

We have so far worked with $C^{2,\alpha}$ interfaces. We conclude by showing that every such
interface is real analytic. A slight modification of the change of variables used in
\cite[section~6]{MW} will be useful here. If the fluid rotates with the wave, the relative
stream function vanishes everywhere and cannot be used as a coordinate. The solution of the
auxiliary Dirichlet problem \eqref{eq:global2-torsion}, however, has a non-vanishing normal
derivative even in this case.

\begin{theorem}\label{th:planar-analytic}
Let $D$ be a bounded simply connected domain of area $\pi R^2$ with a $C^{2,\alpha}$ Jordan
boundary. Suppose that $\mu>-\lambda_D$ and that \eqref{eq:2d} holds. Then $\partial D$ is
real analytic. The stream function is real analytic up to the boundary, and a Riemann map of
$\Disk$ onto $D$ extends holomorphically across $\Circle$.
\end{theorem}

\begin{proof}
Let $T=T_{\mu,D}$. We first observe that the boundary is smooth. Indeed, if $\partial D$ is
of class $C^{k,\alpha}$ for $k\geq2$, then $T\in C^{k,\alpha}(\overline D)$ by the Dirichlet
estimate. Since $\psi=2(a-c)T$, the last equation in \eqref{eq:2d} gives $\kappa\in
C^{k-1,\alpha}$. Writing the interface locally as a graph and solving the curvature equation
for its second derivative gives a $C^{k+1,\alpha}$ graph. Iteration proves the assertion.

Testing $(\Delta-\mu)T=1$ against the positive part of $T$ and using \eqref{eq:gap}, we
obtain $T\leq0$. The strong maximum principle and the boundary point lemma give
\begin{equation}\label{eq:hopf}
 T<0\quad\text{in }D,\qquad \partial_\nu T>0\quad\text{on }\partial D.
\end{equation}
When $\mu<0$ we apply these results to the Laplacian, since $\Delta T=1+\mu T\geq1$.

Fix $x_0\in\partial D$. Write physical points near $x_0$ as $x_0+Q(x,y)$, where $Q$ is a
rotation chosen so that the tangent at the origin of the new coordinates is horizontal and
the fluid lies below the graph. In these coordinates let
\[
 q=x,\qquad p=T(x,y),\qquad y=H(q,p).
\]
This change of variables is invertible in a neighbourhood of the point by \eqref{eq:hopf}.
We have $H_p>0$ and the fluid occupies the side $p<0$. By implicit differentiation,
\[
 p_x=-\frac{H_q}{H_p},\qquad p_y=\frac1{H_p},\qquad
 \Delta p=-\frac{(1+H_q^2)H_{pp}-2H_pH_qH_{qp}+H_p^2H_{qq}}{H_p^3}.
\]
On $p=0$ the outward normal points upwards and the curvature is $-H_{qq}/(1+H_q^2)^{3/2}$.
Thus $H$ satisfies
\begin{align}
 (1+H_q^2)H_{pp}-2H_pH_qH_{qp}+H_p^2H_{qq}
        +(1+\mu p)H_p^3&=0 &&(p<0),\label{eq:analytic-hodograph}\\
 -\frac{\sigma H_{qq}}{(1+H_q^2)^{3/2}}
 +2(a-c)^2\frac{1+H_q^2}{H_p^2}
 -\frac{c^2}{2}|x_0+Q(q,H)|^2-B&=0 &&(p=0).\label{eq:analytic-boundary}
\end{align}
Both equations are analytic for $H_p>0$. The principal matrix of the interior linearisation
is positive definite, with determinant $H_p^2$. To check the complementing condition, put
$b=H_p(0,0)>0$ and note that $H_q(0,0)=0$. Freezing the coefficients of the principal parts
at this point gives
\[
 U_{pp}+b^2 U_{qq}=0\quad(p<0),\qquad -\sigma U_{qq}=0\quad(p=0).
\]
For non-zero tangential frequency $\xi$ the solution decaying as $p\to-\infty$ is
$A\exp(i\xi q+b|\xi|p)$. The boundary condition gives $\sigma\xi^2 A=0$. Thus $A=0$,
independently of $a-c$.

The analytic boundary regularity theorem of Morrey \cite[theorem~6.7.6$'$]{Morrey} now
applies to \eqref{eq:analytic-hodograph} and \eqref{eq:analytic-boundary}. The smoothness
proved above supplies the initial differentiability required for the boundary operator of
order two. Hence $H$ is real analytic up to $p=0$. Its trace gives a real analytic
parametrisation of the interface, and analytic inversion gives the assertion for $T$ and
$\psi$. Interior analyticity follows from the constant coefficient equation. Finally,
Schwarz reflection across the analytic boundary arcs gives the holomorphic extension of the
Riemann map.
\end{proof}

\section*{Acknowledgement}
The research was supported by the National Natural Science Foundation of China (No. 12301133), the Postdoctoral Science Foundation of China (No. 2024T170353) and the Young Elite Scientists Sponsorship Program by JSAST.

\end{document}